\documentclass[12pt]{amsart}
\usepackage{amssymb,amsmath,amsthm,amssymb,amsfonts,amscd}
\usepackage{graphicx}
\graphicspath{ {images/} }
\usepackage{bm}
\usepackage{color, enumerate}
\usepackage[all]{xy}
\usepackage{bigints}
\usepackage{enumitem}
\usepackage[english]{babel}
\usepackage{dsfont} %
\usepackage{hyperref}
\usepackage{verbatim}
\usepackage[mathscr]{euscript}

\usepackage{soul}

\usepackage{etoolbox}%
\patchcmd{\thmhead}{(#3)}{#3}{}{}

\newtheorem{theorem}{Theorem}[section]
\newtheorem{lemma}[theorem]{Lemma}
\newtheorem{definition}[theorem]{Definition}

\newtheorem{proposition}[theorem]{Proposition}
\newtheorem{remark}[theorem]{Remark}

\DeclareMathAlphabet{\mathpzc}{OT1}{pzc}{m}{it}

\newcommand{\N}{\mathbb{N}}

\def\N{{\mathbb{N}}}

\def\eqr{\eqsim_{\mathcal{P}_b(\mathbb{N})}}
\def\lessr{\lesssim_{\mathcal{P}_b(\mathbb{N})}}

\def\0{{\rm \bf{0}}}

\def\B{{\mathcal{B}}}

\DeclareMathOperator*{\esssup}{ess\,sup}
\DeclareMathOperator*{\essinf}{ess\,inf}

\def\B2star{\overline{B}_X^{w(X^{\ast\ast},X^{\ast})}}

\title{On $\ell^{r(\cdot)}$-valued extensions of linear operators}\thanks{This work was partially supported by CONICET PIP  11220200102366CO, UNCOMA PIN I 04/B251 and SIIP 80020240100196UN. The first author has a doctoral position from CONICET}

\keywords{}
\subjclass[2010] {}

\date{}

\begin{document}
\baselineskip=.65cm

\author[Bonich]{Marcos Bonich}
\address[Bonich]{IMAS (UBA-CONICET), Argentina.}
\email{\texttt{mjbonich@dm.uba.ar}}

\author[Carando]{Daniel Carando}
\address[Carando]{Departamento de Matem\'atica, Facultad de Cs. Exactas y Naturales, Universidad de 
Buenos Aires and IMAS (UBA-CONICET), Argentina.}
\email{\texttt{dcarando@dm.uba.ar}}

\author[Mazzitelli]{Martin Mazzitelli}
\address[Mazzitelli]{Instituto Balseiro, CNEA-Universidad Nacional de Cuyo, CONICET, San Carlos de Bariloche, Argentina.}
\email{\texttt{martin.mazzitelli@ib.edu.ar}}

\begin{abstract}
We study $\ell^{r(\cdot)}$-valued extensions of linear operators defined on Lebesgue spaces with variable exponent. For non-atomic measure spaces $(\Omega_1,\nu)$ and $(\Omega_2,\mu)$, we characterize bounded exponents $p(\cdot), q(\cdot)$ and $r(\cdot)$ for which every linear operator $T\colon L^{q(\cdot)}(\Omega_2, \mu)\to L^{p(\cdot)}(\Omega_1, \nu)$ admits a bounded $\ell^{r(\cdot)}$-valued extension. As a consequence, we characterize those exponents $r(\cdot)\in \mathcal{P}_b(\mathbb{N})$ for which $\ell^{r(\cdot)}$ has Fourier type $p\in [1,2]$. In addition, we establish two-weight $\ell^{r(\cdot)}$-valued inequalities for singular integral operators (including the Hilbert transform) and commutators of fractional operators with rough kernels.
\end{abstract}

\maketitle

\section{Introduction and preliminaries}\label{intro}

Vector-valued extensions of linear operators arise from the very beginnings of harmonic analysis, closely related to the study of maximal and singular operators.
Given a bounded linear operator $T\colon L^q(\Omega_2, \mu) \to L^p(\Omega_1, \nu)$, consider the \emph{natural} vector-valued extension given by
$$
\widetilde{T}\left((f_k)_k\right)= \left(T(f_k)\right)_k,
$$
where $(f_k)_k$ is any finite sequence of functions in $L^q(\Omega_2, \mu)$.
Given a Banach sequence space $X$, it is natural to ask if $\widetilde{T}$ extends to a  well-defined bounded operator from $L^q(\mu,X)$ into $L^p(\nu,X)$.
When $X=\ell^r$, this is equivalent to asking if there exists a constant $C\geq 1$ such that
\begin{equation}\label{eq-MaZy-1}
 \left\| \left(\sum_{k=1}^\infty |T(f_k)|^r\right)^{1/r} \right\|_{L^p(\Omega_1, \nu)}  \leq C \|T\|  \left\| \left(\sum_{k=1}^\infty |f_k|^r\right)^{1/r} \right\|_{L^q(\Omega_2, \mu)}
\end{equation}
for all $(f_k)_k \in L^q(\mu,\ell^r)$. These vector-valued inequalities were widely studied by many authors. Since the pioneering work \cite{MarZyg} of Marcinkiewicz and Zygmund, many efforts have been made to determine the 3-tuples $(p, q, r)$ such that \textbf{every} linear operator $T\colon L^q(\Omega_2, \mu)\to L^p(\Omega_1, \nu)$ (not necessarily a singular operator) admits a bounded $\ell^r$-valued extension. In \cite{DefJun}, Defant and Junge completed this characterization by proving the following: define for each $1\leq p,q,r \leq \infty$ the interval
\begin{equation}\label{intervalo}
I(p,q) = \left\{
\begin{array} {c l}
(q,2] & \text{if $p<q<2$,}\\
\left[2,p\right)  & \text{if $2<p<q$,}\\
\left[ \min\{2,q\}, \max\{2,p\} \right]  & \text{otherwise;}
\end{array}
\right .
\end{equation}
then, every linear operator $T\colon L^q(\Omega_2, \mu)\to L^q(\Omega_1, \nu)$ has an $\ell^r$-valued bounded extension if and only if $r \in I(p,q)$ (except for the cases $q=1$ and $p=\infty$, for which there are $\ell^r$-valued bounded extensions for every $1\leq r \leq \infty$).
Also, in \cite{GasMal, RdFTor}, the authors addressed some related problems such as $E$-valued extensions of operators for some Banach spaces $E\neq \ell^r$ and vector-valued inequalities for operators between Banach lattices.

In \cite{BonCarMaz} we studied $\ell^r$-valued inequalities for linear operators defined on variable Lebesgue spaces. 
Specifically, we characterized the (bounded) exponents  $p(\cdot)$, $q(\cdot)$ and the exponents $1\leq r\leq \infty$ such that every operator  
$T\colon L^{q(\cdot)}(\Omega_2, \mu)\to L^{p(\cdot)}(\Omega_1, \nu)$ admits a bounded $\ell^r$-valued extension.
This is equivalent to the existence of $C\geq 1$ such that the inequality
\begin{equation}\label{MZ p variable}
 \left\| \left(\sum_{k=1}^N |T(f_k)|^r\right)^{1/r} \right\|_{L^{p(\cdot)}(\Omega_1, \nu)}  \leq C \|T\| \left\| \left(\sum_{k=1}^N |f_k|^r\right)^{1/r} \right\|_{L^{q(\cdot)}(\Omega_2, \mu)}
\end{equation}
holds for every such $T$, every $N\in \mathbb{N}$ and every finite sequence $(f_k)_{k=1}^N$  in $ L^{q(\cdot)}(\Omega_2, \mu)$. 
In \cite[Theorem~3.1]{BonCarMaz} we proved for non-atomic measures $\nu$  and $\mu$, exponents $p(\cdot)\in \mathcal{P}_b(\Omega_1,\nu)$, $q(\cdot)\in \mathcal{P}_b(\Omega_2,\mu)$ (see the definitions below) and $1\leq r\leq\infty$, that \eqref{MZ p variable} hold for every $T$ if and only if $r \in I(p_-,q_+)$, where $I(p_-,q_+)$ is the interval defined in \eqref{intervalo} and $p_-$ and $p_+$ are as in \eqref{def_p+p-}.

Variable Lebesgue spaces, which fit into the more general theory of Musielak-Orlicz spaces, were introduced by Orlicz in the `30's related to some properties of Fourier series and later in the `50's were systematically studied by Nakano \cite{Nak1, Nak2}, as a special case of his theory of modular spaces. 
Let us briefly recall some definitions to fully understand the statement of our main result. 
Given $(\Omega, \Sigma, \nu)$ a $\sigma$-finite complete measure space, we denote by $\mathcal{P}(\Omega,\nu)$  the set of all $\nu$-measurable functions (exponents) $p(\cdot) \colon \Omega \to [1,\infty]$ and by $$\mathcal{P}_b(\Omega,\nu)=\{p(\cdot)\in \mathcal{P}(\Omega,\nu):\,\, 1<p_-\leq p_+<\infty\}$$  the set of all bounded exponents where, as usual,
\begin{equation}\label{def_p+p-}
p_{_-}=\essinf_{x\in \Omega}p(x) \quad \text{and} \quad p_{_+}=\esssup_{x\in \Omega}p(x).
\end{equation}
Now, let $\rho_{p(\cdot)}(\cdot)$ be the modular functional associated to $p(\cdot)$ given by
$$
\rho_{p(\cdot)}(f)=\int_{\Omega\setminus \Omega^{p(\cdot)}_\infty}|f(x)|^{p(x)}d\nu(x) + \|f\|_{L^\infty(\Omega^{p(\cdot)}_\infty)},
$$
where
$
\Omega^{p(\cdot)}_\infty=\{x\in \Omega:\,\, p(x)=\infty\}.
$
We denote by $L^{p(\cdot)}(\Omega, \nu)$  the Banach space of $\nu$-measurable functions $f$ such that $\rho_{p(\cdot)}(f/\lambda)<\infty$ for some $\lambda>0$, endowed with the norm
$$
\|f\|_{L^{p(\cdot)}(\Omega, \nu)}=\inf\{\lambda>0:\,\, \rho_{p(\cdot)}(f/\lambda)\leq 1\}.
$$
If there is no ambiguity, we simply write this norm as $\|\cdot\|_{L^{p(\cdot)}(\nu)}$ or $\|\cdot\|_{L^{p(\cdot)}(\Omega)}$. We also denote $L^{p(\cdot)}(\nu, X)$ to the Banach-space-valued Bochner--Lebesgue space of $\nu$-measurable functions $f\colon \Omega\to X$ endowed with the norm
$$
\|f\|_{L^{p(\cdot)}(\nu, X)}=\inf\{\lambda>0:\,\, \rho_{p(\cdot)}(\|f(\cdot)/\lambda\|_X)\leq 1\}.
$$
It is worth mentioning that, although many of the results of the article may hold in general, we will only deal with bounded exponents unless stated otherwise.

In what follows, we are interested in extending the result obtained in \cite{BonCarMaz} to the context of $\ell^{r(\cdot)}$-valued inequalities. Following the previous definition of variable Lebesgue spaces, given $r(\cdot)=(r(k))_k$ with $1\leq r(k)\leq\infty$, we denote by $\ell^{r(\cdot)}$ the space of all sequences $a=(a_k)_k \subset \mathbb{R}$ such that
$$
\|a\|_{r(\cdot)}=\inf\{\lambda>0:\,\, \rho_{r(\cdot)}(a/\lambda)\leq 1\},
$$
where 
$$
\rho_{r(\cdot)}(a)=\sum_{k\in \mathbb{F}_{r(\cdot)}} |a_k|^{r(k)} + \sup\{|a_k|:\,\, k\in\mathbb{N}\setminus \mathbb{F}_{r(\cdot)}\}
$$
and $\mathbb{F}_{r(\cdot)}=\{k\in \mathbb{N}:\,\, r(k)<\infty\}$.
In his early work \cite{Orl}, Orlicz noted that under some assumptions on $r(\cdot)$, 
$$
\rho_{r(\cdot)}(a)<\infty\quad \text{if and only if}\quad \rho_{r}(a)<\infty
$$
for some fixed $1\leq r< \infty$. Much later, the conditions under which two variable sequence spaces $\ell^{r(\cdot)}$ and $\ell^{s(\cdot)}$ have equivalent norms were described by Nekvinda in \cite{Nek1, Nek2} and Lang and Nekvinda in \cite{LanNek}. 
We summarize these conditions in the following lemma, which can be found in \cite[Theorem~3.12]{LanNek}.

\begin{lemma}[\cite{LanNek}]\label{thm Lang Nekvinda}
Let $r(\cdot), s(\cdot)\in \mathcal{P}_b(\mathbb{N})$ and set $\mathbb{A}=\{k\in \mathbb{N}:\,\, r(k)\neq s(k)\}$. Then, the norms in $\ell^{r(\cdot)}$ and $\ell^{s(\cdot)}$ are equivalent if and only if
there is $0<c<1$ such that 
\begin{equation}\label{condition exponents}
 \sum_{k\in \mathbb{A}}c^{{{\displaystyle|}\frac{1}{r(k)}-\frac{1}{s(k)}{\displaystyle|}^{-1}}}<\infty. 
\end{equation}
\end{lemma} 
In case that $r(k)\to r_0$ as $k\to\infty$, the previous lemma asserts that the norms in $\ell^{r(\cdot)}$ and $\ell^{r_0}$ are equivalent if and only if there is $0<c<1$ such that
\begin{equation}\label{condition exponents 2}
\sum_{k\in \mathbb{A}}c^{\left|\frac{1}{r(k)}-\frac{1}{r_0}\right|^{-1}}<\infty.
\end{equation}
In this case, we will say that $r(k)$ tends \emph{fast} to $r_0$ (otherwise, we will say that $r(k)$ tends \emph{slowly} to $r_0$). The reason for this terminology is the following: suppose $r(k)=r_0+\xi_k$ with $\xi_k>0$, $\xi_k\to 0$. Then, condition \eqref{condition exponents 2} is equivalent to
$$
\sum_{k=1}^\infty c^{\frac{r_0^2}{\xi_k}}<\infty,
$$
which clearly depends on the rate of convergence of $\xi_k$ to 0. 

\subsection{Main results} \label{subsection main results} We give now a short preview of the results of the article. We start with a definition that plays a central role throughout the work.
\begin{definition}
    We denote by $k_{q(\cdot), p(\cdot)}(r(\cdot))$ the infimum of all constants $C\geq 1$ such that
\begin{equation}\label{MZ r y p variable}
 \left\| \|(T(f_k))_{k=1}^N\|_{r(\cdot)} \right\|_{L^{p(\cdot)}(\Omega_1, \nu)}  \leq C \|T\| \left\| \|(f_k)_{k=1}^N\|_{r(\cdot)} \right\|_{L^{q(\cdot)}(\Omega_2, \mu)}
\end{equation}
holds for every $T\colon L^{q(\cdot)}(\Omega_2, \mu)\to L^{p(\cdot)}(\Omega_1, \nu)$, every $N\in \mathbb{N}$ and every finite sequence $(f_k)_{k=1}^N$  in $ L^{q(\cdot)}(\Omega_2, \mu)$ (again, we set $k_{q(\cdot),p(\cdot)}(r(\cdot))=\infty$ if  no such constant exists). 

Also, for each $n\in\mathbb{N}$ we define $k_{q(\cdot),p(\cdot)}^{(n)}(r(\cdot))$ as the infimum taken over all constants $C\geq 1$ satisfying \eqref{MZ r y p variable} for every $T$ but only for finite sequences of $n$ functions $(f_k)_{k=1}^n$.
\end{definition}
We aim to characterize those $r(\cdot)\in \mathcal{P}_b(\mathbb{N})$ for which every operator $T\colon L^{q(\cdot)}(\Omega_2, \mu)\to L^{p(\cdot)}(\Omega_1, \nu)$ admits a bounded $\ell^{r(\cdot)}$-valued extension, thus extending the result obtained in \cite{BonCarMaz}. Recall the definition, for constant exponents $p,q$, of the intervals
$$I(p,q) = \left\{
\begin{array} {c l}
(q,2] & \text{if $p<q<2$,}\\
\left[2,p\right)  & \text{if $2<p<q$,}\\
\left[ \min\{2,q\}, \max\{2,p\} \right]  & \text{otherwise.}
\end{array}
\right .$$
Our main result in this direction is the following.
\begin{theorem}\label{main thm}
    Let $(\Omega_1,\nu)$ and $(\Omega_2,\mu)$ be non-atomic measure spaces, $p(\cdot)\in \mathcal{P}_b(\Omega_1,\nu)$, $q(\cdot)\in \mathcal{P}_b(\Omega_2,\mu)$ and let $r(\cdot)\in \mathcal{P}_b(\mathbb{N})$. Then, $k_{q(\cdot), p(\cdot)}(r(\cdot))<\infty$ if and only if $(r(k))_k$ has no accumulation point $r_0\notin I(p_-, q_+)$ and there is no subsequence $(r(k_j))_j$ with $r(k_j)\notin I(p_-, q_+)$ converging slowly to some $r_0\in I(p_-, q_+)$.
\end{theorem}

The proof of Theorem~\ref{main thm} relies on several auxiliary results, particularly certain properties for the constants $k_{q(\cdot), p(\cdot)}(r(\cdot))$ such as monotonicity properties, a duality formula and elementary properties concerning the behavior of $k_{q(\cdot), p(\cdot)}(r(\cdot))$ with respect to the variable $r(\cdot)$. We state and prove them in Section~\ref{results}. It is worth noting that the mentioned properties and even the proof of Theorem~\ref{main thm} go \emph{in the same spirit} of many of the results obtained in \cite{BonCarMaz, DefJun, GasMal}. There is, however, a key lemma (see Lemma~\ref{stable} below) that allows us to address $\ell^{r(\cdot)}$-valued inequalities instead of the classical $\ell^r$-valued inequalities. We briefly point out the content of this lemma, which is an adaptation of the following probabilistic argument used by Marcinkiewicz and Zygmund in their treatment of vector-valued inequalities for linear operators: 
if $0<s<r<2$ (or $r=2$ and $0<s<\infty$) and $(w_k)_k$ is  a sequence of $r$-stable independent random variables defined on $\left[ 0,1 \right]$ with absolute $s$-th moment $c_{r,s}$, then
\begin{equation*}
\left( \int_{0}^{1} \left| \sum_{k=1}^{N}a_kw_k(t) \right|^sdt  \right)^{\frac{1}{s}}=c_{r,s}\left( \sum_{k=1}^{N} \left| a_k \right|^r \right)^{\frac{1}{r}}
\end{equation*}
for every sequence $\{a_k\}_{k=1}^N\subset \mathbb{R}$ and any $N\in \mathbb{N}$ (see, for instance, \cite[21.1.3]{Pie}). The use of $r$-stable random variables is crucial to obtain $\ell^r$-valued inequalities (this argument goes back to \cite{MarZyg}), since it allows to change the $\ell^r$-norm of the sequences $(T(f_k))_k$ by the absolute $s$-th moment of $\sum_{k=1}^{N} T(f_k)w_k(t)$, and this enables to use the linearity and boundedness of $T$. Now, it is natural to ask what happens when we consider a sequence $(w_k)_k$ of independent stable random variables which are not necessarily equally distributed (that is, each $w_k$ is $r(k)$-stable and $r(k)$ may vary with $k$). In Lemma~\ref{stable} we show that, in that case, it is possible to relate the absolute $s$-th moment of $\sum_{k=1}^{N} T(f_k)w_k(t)$ with the $\ell^{r(\cdot)}$-norm of the sequence $(T(f_k))_k$. This is the starting point to prove a monotonicity property of $k_{q(\cdot), p(\cdot)}(r(\cdot))$ in the variable $r(\cdot)$, which is fundamental in the proof of Theorem~\ref{main thm}.

\subsubsection*{Applications} Once Theorem~\ref{main thm} is established, we turn to the study of the Fourier type of the spaces $\ell^{r(\cdot)}$. Applying Theorem~\ref{main thm} (together with some of the ideas from its proof) we characterize the bounded exponents $r(\cdot)$ such that $\ell^{r(\cdot)}$ has Fourier type $p\in [1,2]$. In Theorem~\ref{Fourier type variable} we show that $\ell^{r(\cdot)}$ has Fourier type $p$ if and only if $(r(k))_k$ has no accumulation point $r_0\notin [p,p']$ and there is no subsequence $(r(k_j))_j$ with $r(k_j)\notin [p,p']$ converging slowly to either $p$ or $p'$.

Finally, as an immediate application of Theorem~\ref{main thm}, we establish new vector-valued inequalities in two specific directions: first, we provide two-weight estimates for singular operators; second, we obtain results for commutators of fractional integral operators with rough kernels.
It is worth noting that, while  vector-valued inequalities for singular operators were widely studied in the general framework of UMD-spaces (see Section~\ref{applications} for a more detailed discussion), the existing theory does not appear to cover the two-weight setting and the case of singular operators with rough kernels. Our approach allows us to derive  $\ell^{r(\cdot)}$-valued inequalities in frameworks in which, to the best of our knowledge, no such results were previously known.

\subsection{Structure of the article}
The article is organized as follows.
In Section~\ref{results} we prove the already mentioned properties of the constants $k_{q(\cdot),p(\cdot)}(r(\cdot))$. We begin, in Proposition~\ref{lemma LN}, with the properties concerning the behavior of $k_{q(\cdot), p(\cdot)}(r(\cdot))$ with respect to the variable $r(\cdot)$.
In Proposition~\ref{duality}, we prove a duality formula for $k_{q(\cdot),p(\cdot)}(r(\cdot))$ that turns out to be a very useful tool in what follows. The monotonicity results are stated in Theorem~\ref{decreasing and increasing}, the proof of which makes use of our key Lemma~\ref{stable}. We finish Section~\ref{results} with an outline of the proof of Theorem~\ref{main thm}, while the full proof and the technical details are deferred to Section~\ref{proof of main thm}. 
We devote Section~\ref{applications} to the applications of Theorem~\ref{main thm}.

All Banach spaces considered throughout the article are real (although the results can be extended to the complex case) and the measure spaces $(\Omega, \nu)$ are $\sigma$-finite. We refer the reader to \cite{CruFio, DieHarHasRuz} as general references on variable Lebesgue spaces.

\section{Auxiliary results}\label{results}

\subsection{Some elementary properties}

In the sequel, we write $$k_{q_1(\cdot), p_1(\cdot)}(r_1(\cdot)) \lesssim  k_{q_2(\cdot), p_2(\cdot)}(r_2(\cdot))$$ 
to mean that there exists a universal constant $C>0$ (independent of $p(\cdot), q(\cdot)$ and $r(\cdot)$) such that
\begin{equation*}
    k_{q_1(\cdot), p_1(\cdot)}(r_1(\cdot))\leq C k_{q_2(\cdot), p_2(\cdot)}(r_2(\cdot)).
\end{equation*}
We also write $k_{q_1(\cdot), p_1(\cdot)}(r_1(\cdot)) \eqsim  k_{q_2(\cdot), p_2(\cdot)}(r_2(\cdot))$ whenever $k_{q_1(\cdot), p_1(\cdot)}(r_1(\cdot)) \lesssim  k_{q_2(\cdot), p_2(\cdot)}(r_2(\cdot))$ and $k_{q_2(\cdot), p_2(\cdot)}(r_2(\cdot)) \lesssim  k_{q_1(\cdot), p_1(\cdot)}(r_1(\cdot))$. 
If we allow the constants to depend on $r_1(\cdot), r_2(\cdot)$, we write $$k_{q_1(\cdot), p_1(\cdot)}(r_1(\cdot)) \lessr k_{q_2(\cdot), p_2(\cdot)}(r_2(\cdot))\quad \text{and}\quad k_{q_1(\cdot), p_1(\cdot)}(r_1(\cdot)) \eqr k_{q_2(\cdot), p_2(\cdot)}(r_2(\cdot))$$ instead.

The next proposition collects some elementary properties of the constants $k_{q(\cdot), p(\cdot)}(r(\cdot))$, focusing in particular on their behavior with respect to the variable $r(\cdot)$.

\begin{proposition}\label{equivalent r}\label{lemma LN}
Let $(\Omega_1,\nu)$ and $(\Omega_2,\mu)$ be non-atomic measure spaces, $p(\cdot)\in \mathcal{P}_b(\Omega_1,\nu)$, $q(\cdot)\in \mathcal{P}_b(\Omega_2,\mu)$ and $r(\cdot), s(\cdot)\in \mathcal{P}_b(\mathbb{N})$.
\begin{enumerate}[label=(\roman*)]
\item If $\ell^{r(\cdot)}$ and $\ell^{s(\cdot)}$ have equivalent norms, then $k_{q(\cdot), p(\cdot)}(r(\cdot))\eqr k_{q(\cdot), p(\cdot)}(s(\cdot))$.
\item If $s(\cdot)$ is a subsequence of $r(\cdot)$, then $k_{q(\cdot), p(\cdot)}(s(\cdot))\leq k_{q(\cdot), p(\cdot)}(r(\cdot))$.
\item If $r(\cdot)$ has a subsequence that converges to some $r_0\notin I(p_-, q_+)$, then $k_{q(\cdot), p(\cdot)}(r(\cdot))=\infty$.
\item If $r_*$ is an accumulation point of $r(\cdot)$, then $k_{q(\cdot),p(\cdot)}(r_*)\lessr k_{q(\cdot),p(\cdot)}(r(\cdot))$. 
\item If $\mathbb{A}_i=\{k_n^i:\,\, n\in \mathbb{N}\}$, $i=1,2$, are disjoint (infinite) subsets of $\mathbb{N}$ such that $\mathbb{N}=\mathbb{A}_1\cup \mathbb{A}_2$,
$r_1(n)=r(k^1_n)$ and $r_2(n)=r(k^2_n)$,
then 
$$k_{q(\cdot),p(\cdot)}(r(\cdot))\leq k_{q(\cdot),p(\cdot)}(r_1(\cdot)) + k_{q(\cdot),p(\cdot)}(r_2(\cdot)).
$$
\item If $\sigma\colon \mathbb{N}\to \mathbb{N}$ is a permutation and $r_\sigma(\cdot)=(r(\sigma(k)))_k$, then $k_{q(\cdot),p(\cdot)}(r(\cdot))=k_{q(\cdot),p(\cdot)}(r_\sigma(\cdot))$
\end{enumerate}
\end{proposition}

\begin{proof}
Item $(i)$ is immediate. To prove $(ii)$, let $n_k$ be such that $s(k)=r(n_k)$, consider any sequence of functions $(f_k)_k$ in $L^{q(\cdot)}(\Omega_2,\mu)$, and let $(g_k)_k$ be such that $g_{n_k}=f_k$ and $g_k=0$ otherwise. Then, 
\begin{eqnarray*}
\left\| \|(T(f_k))_k\|_{s(\cdot)} \right\|_{L^{p(\cdot)}(\Omega_1, \nu)} &=&
\left\| \|(T(g_k))_k\|_{r(\cdot)} \right\|_{L^{p(\cdot)}(\Omega_1, \nu)}\\
&\leq& k_{q(\cdot), p(\cdot)}(r(\cdot))\, \|T\| \left\| \|(g_k)_k\|_{r(\cdot)} \right\|_{L^{q(\cdot)}(\Omega_2, \mu)}\\
&=& k_{q(\cdot), p(\cdot)}(r(\cdot))\, \|T\| \left\| \|(f_k)_k\|_{s(\cdot)} \right\|_{L^{q(\cdot)}(\Omega_2, \mu)},
\end{eqnarray*}
which gives $k_{q(\cdot), p(\cdot)}(s(\cdot))\leq k_{q(\cdot), p(\cdot)}(r(\cdot))$.

To prove $(iii)$, let $s_1(k)=r(n_k)$ where $r(n_k)\to r_0$ as $k\to\infty$.
Eventually passing to a sub-subsequence, we may suppose that $s_1(k)$ tends fast to $r_0$, that is, there exists $0<c<1$ such that 
$$
\sum_{k\in \mathbb{A}}c^{\left|\frac{1}{s_1(k)}-\frac{1}{r_0}\right|^{-1}}<\infty,
$$
where $\mathbb{A}=\{k:\,\, s_1(k)\neq r_0\}$. 
Now, by Lemma~\ref{thm Lang Nekvinda} we know that the norm in $\ell^{s_1(\cdot)}$ is equivalent to the norm in $\ell^{r_0}$ and, since $k_{q(\cdot), p(\cdot)}(r_0)=\infty$, we deduce from items $(i)$ and $(ii)$ that $k_{q(\cdot), p(\cdot)}(r(\cdot))=\infty$.
Item $(iv)$ follows by arguing similarly, taking a subsequence of $r(\cdot)$ converging \emph{fast} to $r_*$. 

To prove $(v)$ take any $T\colon L^{q(\cdot)}(\Omega_2, \mu)\to L^{p(\cdot)}(\Omega_1, \nu)$ and any finite sequence $(f_k)_k\in L^{q(\cdot)}(\Omega_2, \mu)$, and note that
\begin{eqnarray*}
    \left\| \|(T(f_k))_k\|_{r(\cdot)} \right\|_{L^{p(\cdot)}(\Omega_1, \nu)}&\leq& \left\| \|(T(f_{k^1_n}))_{n}\|_{r_1(\cdot)} + \|(T(f_{k^2_n}))_{n}\|_{r_2(\cdot)} \right\|_{L^{p(\cdot)}(\Omega_1, \nu)}\\
    &\leq&
    \left\| \|(T(f_{k^1_n}))_{n}\|_{r_1(\cdot)}\right\|_{L^{p(\cdot)}(\Omega_1, \nu)} + \left\|\|(T(f_{k^2_n}))_{n}\|_{r_2(\cdot)} \right\|_{L^{p(\cdot)}(\Omega_1, \nu)}\\
    &\leq& k_{q(\cdot),p(\cdot)}(r_1(\cdot)) \|T\| \left\| \|(f_{k^1_n})_{n}\|_{r_1(\cdot)}\right\|_{L^{q(\cdot)}(\Omega_2, \mu)} + \\ && k_{q(\cdot),p(\cdot)}(r_2(\cdot)) \|T\| \left\| \|(f_{k^2_n})_{n}\|_{r_2(\cdot)}\right\|_{L^{q(\cdot)}(\Omega_2, \mu)}\\
    &\leq& (k_{q(\cdot),p(\cdot)}(r_1(\cdot)) + k_{q(\cdot),p(\cdot)}(r_2(\cdot)))\|T\| \left\| \|(f_{k})_{k}\|_{r(\cdot)}\right\|_{L^{q(\cdot)}(\Omega_2, \mu)}.
\end{eqnarray*}
This proves the desired statement.

Finally, to prove $(vi)$ simply note that $\|(f_k)_k\|_{r_\sigma(\cdot)}= \|(f_{\sigma^{-1}(k)})_k\|_{r(\cdot)}$.
\end{proof}

For constant exponents it is known that $k_{q,p}(r)=k_{p', q'}(r')$ for every $1\leq p,q,r\leq \infty$, where $p'$ is the \emph{conjugate exponent} satisfying $\frac{1}{p}+\frac{1}{p'}=1$ (see \cite{DefJun, GasMal}). In \cite[Proposition~2.2]{BonCarMaz} we extended this duality property for variable exponents $p(\cdot)\in\mathcal{P}_b(\Omega_1,\nu)$ and $q(\cdot)\in \mathcal{P}_b(\Omega_2,\mu)$. Specifically, we proved that $k_{q(\cdot), p(\cdot)}(r)\eqsim k_{p'(\cdot), q'(\cdot)}(r')$ for every $1\leq r\leq \infty$. Here, given $p\colon \Omega \to [1,\infty]$ we define the \emph{conjugate exponent} $p'\colon \Omega \to [1,\infty]$ as
$$
\frac{1}{p(x)}+\frac{1}{p'(x)}=1.
$$
Recall that, if we consider
$$
\|f\|_{L^{p(\cdot)}(\nu)}'=\sup \int_\Omega |f(x)g(x)|d\nu(x),
$$
where the supremum is taken over all $g\in L^{p'(\cdot)}(\Omega, \nu)$ with $\|g\|_{L^{p'(\cdot)}(\nu)}\leq 1$, then it is known that
\begin{equation}\label{normas equivalentes}
\frac{1}{2}\|f\|_{L^{p(\cdot)}(\nu)} \leq \|f\|_{L^{p(\cdot)}(\nu)}' \leq 2 \|f\|_{L^{p(\cdot)}(\nu)}
\end{equation}
for every $f\in L^{p(\cdot)}(\Omega, \nu)$ and every $p(\cdot)\in \mathcal{P}(\Omega, \nu)$. The map
$$
\Phi_g(f)=\int_{\Omega}f(x)g(x)d\nu(x)
$$
is a linear functional in $(L^{p(\cdot)}(\nu))'$ whenever $g\in L^{p'(\cdot)}(\nu)$ and $g\mapsto \Phi_g$ is an isomorphism if and only if $p_+<\infty$ (see \cite{KovRak}). Consequently, $L^{p(\cdot)}(\nu)$ is reflexive if and only if $1<p_-\leq p_+<\infty$.
For variable exponents $r(\cdot)\in \mathcal{P}_b(\mathbb{N})$ we have the following.

\begin{proposition}\label{duality}
Let $p(\cdot)\in \mathcal{P}_b(\Omega_1,\nu)$, $q(\cdot)\in \mathcal{P}_b(\Omega_2,\mu)$ and $r(\cdot) \in \mathcal{P}_b(\mathbb{N})$. Then, $$k_{q(\cdot), p(\cdot)}(r(\cdot))\eqsim k_{p'(\cdot), q'(\cdot)}(r'(\cdot)).$$
\end{proposition}

\begin{proof}
We follow the same lines as the proof of \cite[Proposition~2.2]{BonCarMaz}. 
Consider a linear operator $T:L^{p'(\cdot)}(\Omega_1, \nu)\longrightarrow L^{q'(\cdot)}(\Omega_2, \mu)$ and its adjoint operator $T^*:(L^{q'(\cdot)}(\Omega_2, \mu))'\longrightarrow (L^{p'(\cdot)}(\Omega_1, \nu))'$. By the already mentioned reflexivity of the spaces $L^{p(\cdot)}(\Omega_1, \nu)$ and $L^{q(\cdot)}(\Omega_2, \mu)$,  we may think of $T^*$ as an operator from $L^{q(\cdot)}(\Omega_2, \mu)$ to $L^{p(\cdot)}(\Omega_1, \nu)$ with norm $\left\| T^* \right\|\lesssim \left\| T \right\|$.
The vector-valued extension of $T^*$, which we call $\widetilde{T^*}$, is bounded from $L^{q(\cdot)}(\mu, \ell^{r(\cdot)})$ to $L^{p(\cdot)}(\nu, \ell^{r(\cdot)})$ with
	\begin{equation*}
		 \|\widetilde{T^*} \|\leq k_{q(\cdot),p(\cdot)}(r(\cdot)) \left\| T^* \right\|.
	\end{equation*}
	Now, transposing again and using
 the duality formula for Banach-space-valued Bochner--Lebesgue spaces with variable exponent proved in \cite[Theorem~2]{CheXu},
we may view $(\widetilde{T^*})^*$ as an operator from $L^{p'(\cdot)}(\mu, \ell^{r'(\cdot)})$ into $L^{q'(\cdot)}(\nu, \ell^{r'(\cdot)})$. This operator is the natural vector-valued extension of $T$ and, hence, we obtain $k_{p'(\cdot),q'(\cdot)}(r'(\cdot))\lesssim k_{q(\cdot),p(\cdot)}(r(\cdot))$. The reverse inequality follows analogously.
\end{proof}

To finish this subsection, we state a result that can be found in \cite[Lemma~3.2]{BonCarMaz} for constant exponents $r$. The proof for variable $r(\cdot)\in \mathcal{P}_b(\mathbb{N})$ is completely analogous. In what follows, given two measure spaces $(\Omega_1,\nu)$, $(\Omega_2,\mu)$, we denote by $k_{L^{q(\cdot)}(\Omega_2), L^{p(\cdot)}(\Omega_1)}(r(\cdot))$ the constant $k_{q(\cdot), p(\cdot)}(r(\cdot))$, in order to make explicit the domain in which the exponents $p(\cdot), q(\cdot)$ are defined.

\begin{lemma}\label{David Lebon}
Let $(\Omega_1,\nu)$, $(\Omega_2,\mu)$ be measure spaces, $p(\cdot)\in \mathcal{P}_b(\Omega_1,\nu)$, $q(\cdot)\in \mathcal{P}_b(\Omega_2,\mu)$ and $r(\cdot)\in \mathcal{P}_b(\mathbb{N})$. For all measurable subsets  $\widetilde{\Omega_1} \subset\Omega_1$ and $\widetilde{\Omega_2}\subset \Omega_2$ we have $$k_{L^{q(\cdot)}(\widetilde{\Omega_2}), L^{p(\cdot)}(\widetilde{\Omega_1})}(r(\cdot))\leq k_{L^{q(\cdot)}(\Omega_2), L^{p(\cdot)}(\Omega_1)}(r(\cdot)).$$
\end{lemma}

\subsection{Monotonicity properties}

Now we move towards the monotonicity properties of the constants $k_{q(\cdot), p(\cdot)}(r(\cdot))$. 
The proof of the monotonicity in $r(\cdot)$ relies on the following two lemmas. The first one follows line by line that of its constant exponent version (see \cite[Equation (9)]{GasMal}). 
\begin{lemma}\label{lemma_of_inequality_with_integrals}
	Let $p(\cdot)\in \mathcal{P}(\Omega_1, \nu)$, $q(\cdot)\in \mathcal{P}(\Omega_2, \mu)$ and $1\leq r < \infty$. Then,
	\begin{equation*}
		\left\| \left(\int_{0}^{1}\Big|\sum_{k=1}^{N}T(f_k)g_k(t)\Big|^rdt\right)^{\frac{1}{r}} \right\|_{L^{p(\cdot)}(\Omega_1, \nu)}
		\leq
		k_{q(\cdot),p(\cdot)}(r)\left\| T \right\|\left\| \left(\int_{0}^{1}\Big|\sum_{k=1}^{N}f_kg_k(t)\Big|^rdt\right)^{\frac{1}{r}} \right\|_{L^{q(\cdot)}(\Omega_2, \mu)}
	\end{equation*}
	for every bounded linear operator $T:L^{q(\cdot)}(\Omega_2, \mu)\to L^{p(\cdot)}(\Omega_1, \nu)$, every $(f_k)_{k=1}^N\subset L^{q(\cdot)}(\Omega_2, \mu)$ and $(g_k)_{k=1}^N\subset L^{r}[0,1]$ and every $N\in \mathbb{N}$.
\end{lemma}

The second lemma is a generalization to the variable setting of a classical property of independent stable random variables. As we already mentioned in the introduction,
if $0<s<r<2$ (or $r=2$ and $0<s<\infty$) and $(w_k)_k$ is  a sequence of $r$-stable independent random variables defined on $\left[ 0,1 \right]$ with absolute $s$-th moment $c_{r,s}$, then
\begin{equation}\label{stable constant}
\left( \int_{0}^{1} \left| \sum_{k=1}^{N}a_kw_k(t) \right|^sdt  \right)^{\frac{1}{s}}=c_{r,s}\left( \sum_{k=1}^{N} \left| a_k \right|^r \right)^{\frac{1}{r}}
\end{equation}
for every sequence $(a_k)_{k=1}^N\subset \mathbb{R}$ and any $N\in \mathbb{N}$. The following lemma shows that this type of relation still holds when we change the classical $\ell^r$-norm of a sequence by an $\ell^{r(\cdot)}$-norm. The key here is to consider a sequence $(w_k)_k$ of independent stable random variables such that each $w_k$ is $r(k)$-stable (note that they are not equally distributed since $r(k)$ varies with $k$).
Although this result is probably well-known in probability theory, maybe even in the more general setting of Musielak-Orlicz spaces (see, for instance, \cite{AstSuk, Goretal, Mon} for results on sum of independent random variables in the context of Orlicz and general rearrangement invariant spaces, and \cite{Aloetal} for the distribution of random variables corresponding to Musielak-Orlicz norms), we could not find a direct proof of it.  

\begin{lemma}\label{stable}
    Take  $1\leq s< r(\cdot)\leq 2$. Let $(w_k)_k$ be a sequence of independent random variables defined on $[0,1]$ such that $w_k$ is $r(k)$-stable. 
    \begin{enumerate}[label=(\roman*)]
        \item If $s<r_-$, then there exist constants $C^1_{r(\cdot),s}, C^2_{r(\cdot),s}>0$ %
    such that
    $$
    C^1_{r(\cdot),s} \|(a_k)_{k=1}^N\|_{r(\cdot)}\leq \left(\int_0^1\left| \sum_{k=1}^N a_k w_k(t) \right|^s dt\right)^{1/s}\leq C^2_{r(\cdot),s} \|(a_k)_{k=1}^N\|_{r(\cdot)}
    $$
    for every $N\in\mathbb{N}$ and every sequence $(a_k)_{k=1}^N\subset \mathbb{R}$.
    \item If $s=r_-$,   define $\widetilde{w}_k(t)=(r(k)-s)^{1/r(k)}\,w_k(t)$. Then, there exist constants $\widetilde{C}^1_{r(\cdot),s}, \widetilde{C}^2_{r(\cdot),s}>0$ %
    such that
    $$
    \widetilde{C}^1_{r(\cdot),s} \|(a_k)_{k=1}^N\|_{r(\cdot)}\leq \left(\int_0^1\left| \sum_{k=1}^N a_k \widetilde{w}_k(t) \right|^s dt\right)^{1/s}\leq \widetilde{C}^2_{r(\cdot),s} \|(a_k)_{k=1}^N\|_{r(\cdot)}
    $$
    for every $N\in\mathbb{N}$ and every sequence $(a_k)_{k=1}^N\subset \mathbb{R}$.
    \end{enumerate}
     In particular, $\ell^{r(\cdot)}$ is isomorphic to a subspace of $L^s[0,1]$.
\end{lemma}

It is worth noting that, in the proof of item $(i)$, if $r(\cdot)$ is a constant exponent we recover the well-known equality \eqref{stable constant}.

\begin{proof}
   To prove  $(i)$, let $X=\sum_{k=1}^N a_k w_k$ and note that the absolute s-th moment of $X$ is finite since each absolute s-th moment of $w_k$ is finite. Then, by \cite[Lemma~2]{VonBahrEsseen} (see also \cite[Chapter~6.4]{AlbKal}), there exists a constant $K(s)$ such that
   \begin{equation}\label{TomPetty}
   \int_0^1 \left| \sum_{k=1}^N a_k w_k(t)\right|^s dt = \mathbb{E}(|X|^s)=K(s)\int_0^\infty \frac{1-\phi(t)}{t^{s+1}}dt,
   \end{equation}
   where $\phi(t)=e^{-(|ta_1|^{r(1)}+\cdots+|ta_N|^{r(N)})}$ is (the real part of) the characteristic function of $X$. Consider $\lambda_0=\|(a_k)_{k=1}^N\|_{r(\cdot)}$ and note that 
   \begin{equation}\label{Stones}
   \rho\left(\frac{(a_k)_{k=1}^N}{\lambda_0}\right)=1,
   \end{equation}
   where $\rho((a_k)_{k=1}^N)=\sum_{k=1}^N |a_k|^{r(k)}$ is the modular function associated to $\ell^{r(\cdot)}$ (see, for instance, \cite[Proposition~2.21]{CruFio}). Now, by substitution $\tau=t\lambda_0$ in \eqref{TomPetty}, we obtain
   $$
   \int_0^1 \left| \sum_{k=1}^N a_k w_k(t)\right|^s dt=K(s)\, \lambda_0^s\, \underbrace{\int_0^\infty \frac{1-e^{-(\tau^{r(1)}\left|\frac{a_1}{\lambda_0}\right|^{r(1)}+\cdots+\tau^{r(N)}\left|\frac{a_N}{\lambda_0}\right|^{r(N)})}}{\tau^{s+1}}d\tau.}_{(\dag)}
   $$
   We split the integral $(\dag)$ into two parts,
   $$
   (\dag)=\underbrace{\int_0^1 \frac{1-e^{-(\tau^{r(1)}\left|\frac{a_1}{\lambda_0}\right|^{r(1)}+\cdots+\tau^{r(N)}\left|\frac{a_N}{\lambda_0}\right|^{r(N)})}}{\tau^{s+1}}d\tau}_{(\dag_1)} + \underbrace{\int_1^\infty \frac{1-e^{-(\tau^{r(1)}\left|\frac{a_1}{\lambda_0}\right|^{r(1)}+\cdots+\tau^{r(N)}\left|\frac{a_N}{\lambda_0}\right|^{r(N)})}}{\tau^{s+1}}d\tau}_{(\dag_2)}
   $$
   and find bounds for each one. Recall that $1\leq s<r_- \leq r_+\leq 2$. Then, on the one hand, if $0<\tau<1$ we have
   $$
   1- e^{-\tau^{r_+} \rho((a_k)_k/\lambda_0)}\leq 1-e^{-\left(\tau^{r(1)}\left|\frac{a_1}{\lambda_0}\right|^{r(1)}+\cdots+\tau^{r(N)}\left|\frac{a_N}{\lambda_0}\right|^{r(N)}\right)}\leq 1-e^{-\tau^{r_-}\rho((a_k)_k/\lambda_0)}
   $$
   and, by \eqref{Stones}, 
   $$
   \int_0^1 \frac{1- e^{-\tau^{r_+}}}{\tau^{s+1}}d\tau \leq (\dag_1)\leq \int_0^1 \frac{1- e^{-\tau^{r_-}}}{\tau^{s+1}}d\tau
   $$
   (here we need the hypothesis $s<r_-$, otherwise, the latter integral does not converge).
Analogously,
$$
\int_1^\infty \frac{1- e^{-\tau^{r_-}}}{\tau^{s+1}}d\tau \leq (\dag_2)\leq \int_1^\infty \frac{1- e^{-\tau^{r_+}}}{\tau^{s+1}}d\tau.
$$
Putting all together, we obtain
$$
\left[\int_0^1 \frac{1- e^{-\tau^{r_+}}}{\tau^{s+1}}d\tau+ \int_1^\infty \frac{1- e^{-\tau^{r_-}}}{\tau^{s+1}}d\tau\right] \leq  (\dag) \leq \left[\int_0^1 \frac{1- e^{-\tau^{r_-}}}{\tau^{s+1}}d\tau + \int_1^\infty \frac{1- e^{-\tau^{r_+}}}{\tau^{s+1}}d\tau\right].
$$
Calling
$$
K^1_{r(\cdot),s}=\int_0^1 \frac{1- e^{-\tau^{r_+}}}{\tau^{s+1}}d\tau+ \int_1^\infty \frac{1- e^{-\tau^{r_-}}}{\tau^{s+1}}d\tau
$$
and
$$
K^2_{r(\cdot),s}=\int_0^1 \frac{1- e^{-\tau^{r_-}}}{\tau^{s+1}}d\tau + \int_1^\infty \frac{1- e^{-\tau^{r_+}}}{\tau^{s+1}}d\tau,
$$
we obtain
$$
(K(s)K^1_{r(\cdot),s})^{\frac{1}{s}} \, \lambda_0 \leq \left(\int_0^1 \left| \sum_{k=1}^N a_k w_k(t)\right|^s dt\right)^{1/s} \leq (K(s)K^2_{r(\cdot),s})^{\frac{1}{s}} \, \lambda_0,
$$
which is the desired statement.

To prove $(ii)$, setting  $b_k=a_k(r(k)-s)^{1/r(k)}$, we have
\begin{eqnarray*}
\int_0^1\left| \sum_{k=1}^N a_k \widetilde{w}_k(t) \right|^s dt&=&\int_0^1\left| \sum_{k=1}^N b_k w_k(t) \right|^s dt\\
&=&K(s)\int_0^\infty \frac{1-e^{-(|tb_1|^{r(1)}+\cdots+|tb_N|^{r(N)})}}{t^{s+1}}dt, 
\end{eqnarray*}
where we again use \cite[Lemma~2]{VonBahrEsseen} for the last equality. 
As in the proof of $(i)$, we consider $\lambda_0=\|(a_k)_{k=1}^N\|_{r(\cdot)}$ and, by substitution $\tau=t\lambda_0$, we obtain
   $$
   \int_0^1 \left| \sum_{k=1}^N a_k \widetilde{w}_k(t)\right|^s dt=K(s)\, \lambda_0^s\, \underbrace{\int_0^\infty \frac{1-e^{-(\tau^{r(1)}\left|\frac{b_1}{\lambda_0}\right|^{r(1)}+\cdots+\tau^{r(N)}\left|\frac{b_N}{\lambda_0}\right|^{r(N)})}}{\tau^{s+1}}d\tau.}_{(\ast)}
   $$
   It is worth noting that $|b_k|\leq |a_k|$ and, consequently,
   $$
   \left|\frac{b_1}{\lambda_0}\right|^{r(1)}+\cdots+\left|\frac{b_N}{\lambda_0}\right|^{r(N)}\leq \left|\frac{a_1}{\lambda_0}\right|^{r(1)}+\cdots+\left|\frac{a_N}{\lambda_0}\right|^{r(N)}=1.
   $$
   Now we split $(\ast)$ into two parts,
   $$
   (\ast)=\underbrace{\int_0^1 \frac{1-e^{-(\tau^{r(1)}\left|\frac{b_1}{\lambda_0}\right|^{r(1)}+\cdots+\tau^{r(N)}\left|\frac{b_N}{\lambda_0}\right|^{r(N)})}}{\tau^{s+1}}d\tau}_{(\ast_1)} + \underbrace{\int_1^\infty \frac{1-e^{-(\tau^{r(1)}\left|\frac{b_1}{\lambda_0}\right|^{r(1)}+\cdots+\tau^{r(N)}\left|\frac{b_N}{\lambda_0}\right|^{r(N)})}}{\tau^{s+1}}d\tau}_{(\ast_2)}
   $$
   and find bounds for each one. On the one hand, noting that 
   $$
   (1-e^{-1})\, x\leq 1-e^{-x}\leq x\quad \text{for $0\leq x\leq 1$}
   $$
   and that
$$
0\leq \tau^{r(1)}\left|\frac{b_1}{\lambda_0}\right|^{r(1)}+\cdots+\tau^{r(N)}\left|\frac{b_N}{\lambda_0}\right|^{r(N)}\leq 1
$$
whenever $0\leq \tau\leq 1$, we have
   $$
   \int_0^1 \frac{(1-e^{-1})\left(\sum_{k=1}^N\tau^{r(k)}\left|\frac{b_k}{\lambda_0}\right|^{r(k)}\right)}{\tau^{s+1}}d\tau \leq (\ast_1)\leq  \int_0^1 \frac{\sum_{k=1}^N\tau^{r(k)}\left|\frac{b_k}{\lambda_0}\right|^{r(k)}}{\tau^{s+1}}d\tau.
   $$
  Since
   \begin{eqnarray*}
       \int_0^1 \frac{\sum_{k=1}^N\tau^{r(k)}\left|\frac{b_k}{\lambda_0}\right|^{r(k)}}{\tau^{s+1}}d\tau &=& \sum_{k=1}^N \left|\frac{b_k}{\lambda_0}\right|^{r(k)} \int_0^1 \tau^{r(k)-s-1}d\tau\\
       &=& \sum_{k=1}^N \left|\frac{b_k}{\lambda_0}\right|^{r(k)} \frac{1}{r(k)-s}\\
       &=& \rho\left(\frac{(a_k)_{k=1}^N}{\lambda_0}\right) =1,
   \end{eqnarray*}
   we get
   $$
   (1-e^{-1})\leq (\ast_1)\leq 1.
   $$
   On the other hand, we reason as in the proof of $(i)$ to see that
   $$
  0\leq  \int_1^\infty \frac{1- e^{-\tau^{r_-}\rho\left((b_k)_{k}/\lambda_0\right)}}{\tau^{s+1}}d\tau \leq (\ast_2)\leq \int_1^\infty \frac{1- e^{-\tau^{r_+}\rho\left((b_k)_{k}/\lambda_0\right)}}{\tau^{s+1}}d\tau \leq \int_1^\infty \frac{1- e^{-\tau^{r_+}}}{\tau^{s+1}}d\tau.
   $$
   Putting all together, we obtain
   $$
   (K(s)\widetilde{K}^1_{r(\cdot),s})^{\frac{1}{s}} \, \lambda_0 \leq \left(\int_0^1 \left| \sum_{k=1}^N a_k \widetilde{w}_k(t)\right|^s dt\right)^{1/s} \leq (K(s)\widetilde{K}^2_{r(\cdot),s})^{\frac{1}{s}} \, \lambda_0,
   $$
   where $\widetilde{K}^1_{r(\cdot),s}=1-e^{-1}$ and $\widetilde{K}^2_{r(\cdot),s}=1+\int_1^\infty \frac{1- e^{-\tau^{r_+}}}{\tau^{s+1}}d\tau$.
\end{proof}

Now we are ready to prove the desired monotonicity properties.

\begin{theorem}\label{decreasing and increasing} 
	Let $p(\cdot), p_1(\cdot),p_2(\cdot)\in \mathcal{P}_b(\Omega_1, \nu)$,  $q_1(\cdot), q_2(\cdot)\in \mathcal{P}_b(\Omega_2, \mu)$ and $r(\cdot)\in \mathcal{P}_b(\mathbb{N})$.  For arbitrary  $q(\cdot)\in \mathcal{P}(\Omega_2, \mu)$, the following assertions hold.
\begin{enumerate}[label=(\roman*)]	
\item If $1<s_1\leq r(\cdot)\leq s_2 \leq 2$, then
$k_{q(\cdot),p(\cdot)}(s_2)\lessr k_{q(\cdot),p(\cdot)}(r(\cdot))\lessr k_{q(\cdot),p(\cdot)}(s_1)$.
\item If $2\leq s_1\leq r(\cdot) \leq s_2 <\infty$, then 
$k_{q(\cdot),p(\cdot)}(s_1)\lessr k_{q(\cdot),p(\cdot)}(r(\cdot))\lessr k_{q(\cdot),p(\cdot)}(s_2)$.
\item If $p_2(\cdot)\leq p_1(\cdot)$ and $q_1(\cdot)\leq q_2(\cdot)$ almost everywhere, then $k_{q_1(\cdot),p_1(\cdot)}(r(\cdot))\lesssim k_{q_2(\cdot),p_2(\cdot)}(r(\cdot))$.
\end{enumerate}	
\end{theorem}

\begin{proof}

Let us begin by the second inequality in item $(i)$ for the case $s_1<r_-$. By Lemmas~\ref{lemma_of_inequality_with_integrals} and \ref{stable} we have
	\begin{eqnarray*}
		C^1_{r(\cdot),s_1}\left\| \|(T(f_k))_k\|_{r(\cdot)} \right\|_{L^{p(\cdot)}(\Omega_1, \nu)}
		&\leq&
		\left\|\left( \int_{0}^{1} \left| \sum_{k=1}^{N}T(f_k)w_k(t) \right|^{s_1}dt  \right)^{\frac{1}{s_1}}\right\|_{L^{p(\cdot)}(\Omega_1, \nu)}
		\\
		&\leq&
		k_{q(\cdot),p(\cdot)}(s_1)\left\| T \right\|\left\| \left(\int_{0}^{1}\left|\sum_{k=1}^{N}f_kw_k(t)\right|^{s_1}dt\right)^{\frac{1}{s_1}} \right\|_{L^{q(\cdot)}(\Omega_2, \mu)}
		\\
		&\leq&
		k_{q(\cdot),p(\cdot)}(s_1)\left\| T \right\|
        C^2_{r(\cdot),s_1}\left\| \|(f_k)_k\|_{r(\cdot)} \right\|_{L^{q(\cdot)}(\Omega_2, \mu)}.
		\end{eqnarray*}
	Then,
	\begin{equation*}
		\left\| \|(T(f_k))_k\|_{r(\cdot)} \right\|_{L^{p(\cdot)}(\Omega_1, \nu)}
		\leq
        \frac{C^2_{r(\cdot),s_1}}{C^1_{r(\cdot),s_1}}k_{q(\cdot),p(\cdot)}(s_1)\left\| T \right\|\left\| \|(f_k)_k\|_{r(\cdot)} \right\|_{L^{p(\cdot)}(\Omega_1, \nu)}
	\end{equation*}
	and, consequently, $k_{q(\cdot),p(\cdot)}(r(\cdot))\lessr k_{q(\cdot),p(\cdot)}(s_1)$. 
  
    For the case $s_1=r_-$, consider the disjoint subsets
    $$
    \mathbb{A}_1=\{k_n^1:\,\, r(k_n^1)=s_1\} \quad \text{and} \quad  \mathbb{A}_2=\{k_n^2:\,\, r(k_n^2)>s_1\}.
    $$
and let 
$r_1(n)=r(k^1_n)=s_1$ and $r_2(n)=r(k^2_n)$. If $\mathbb{A}_2$ is finite then $\ell^{r(\cdot)}$ and $\ell^{s_1}$ have equivalent norms and the statement follows immediately from Proposition~\ref{equivalent r} $(i)$. If $\mathbb{A}_1$ is finite then $\ell^{r(\cdot)}$ and $\ell^{r_2(\cdot)}$ have equivalent norms and, again by Proposition~\ref{equivalent r} $(i)$, it suffices to show that $k_{q(\cdot),p(\cdot)}(r_2(\cdot))\lessr k_{q(\cdot),p(\cdot)}(s_1)$. This follows exactly as in the proof of the case $s_1<r_-$ but applying item $(ii)$ of Lemma~\ref{stable} (instead of item $(i)$). If both $\mathbb{A}_1$ and $\mathbb{A}_2$ are infinite then 
$$k_{q(\cdot),p(\cdot)}(r(\cdot))\leq k_{q(\cdot),p(\cdot)}(s_1) + k_{q(\cdot),p(\cdot)}(r_2(\cdot))
$$
(see Proposition~\ref{equivalent r} $(v)$) and the statement follows analogously.
    
To show the first inequality in $(i)$, since $1<r_+\leq s_2<2$, by monotonicity (in the constant case) we have $k_{q(\cdot),p(\cdot)}(s_2)\leq k_{q(\cdot),p(\cdot)}(r_+)$. Then, as a consequence of Proposition~\ref{equivalent r} $(iv)$, we have
$$
k_{q(\cdot),p(\cdot)}(s_2)\leq k_{q(\cdot),p(\cdot)}(r_+)\lessr k_{q(\cdot),p(\cdot)}(r(\cdot)).
$$
Item $(ii)$ follows from $(i)$ and duality and item $(iii)$ follows line by line the proof of items $(iii)$ and $(iv)$ in \cite[Theorem~2.1]{BonCarMaz}, changing the norm $\|\cdot\|_r$ by $\|\cdot\|_{r(\cdot)}$.
 \end{proof}

\subsection{Sketch of the proof of Theorem~\ref{main thm}}\label{sketch proof}

We first split the statement of the theorem into four cases, since each will be handled differently. We then outline the main ideas of the proof for each case, sometimes illustrating them in an oversimplified situation/particular case that avoids technicalities but preserves the essence of the argument. Depending on $p_-$ and $q_+$, Theorem~\ref{main thm} reads as follows.
\begin{enumerate}
\item[(C1)] Case $p_-<q_+<2$: \\ $k_{q(\cdot), p(\cdot)}(r(\cdot))<\infty$ if and only if $(r(k))_k$ has no accumulation point $r_0\notin (q_+,2]$ and there is no subsequence $(r(k_j))_j\subset (2,+\infty)$ converging slowly to 2.
\item[(C2)] Case $2<p_-<q_+$: \\ $k_{q(\cdot), p(\cdot)}(r(\cdot))<\infty$ if and only if $(r(k))_k$ has no accumulation point $r_0\notin [2,p_-)$ and there is no subsequence $(r(k_j))_j\subset(1,2)$ converging slowly to 2. 
\item[(C3)]  Case $p_-\leq 2 \leq q_+$: \\ $k_{q(\cdot), p(\cdot)}(r(\cdot))<\infty$ if and only if $(r(k))_k$ tends fast to 2.
\item[(C4)] Case $q_+\leq p_-$: \\ $k_{q(\cdot), p(\cdot)}(r(\cdot))<\infty$ if and only if $(r(k))_k$ has no accumulation point $r_0\notin I(p_-, q_+)$ and there is no subsequence $(r(k_j))_j$ converging slowly to $r_0\in I(p_-, q_+)$ such that $r(k_j)\notin I(p_-, q_+)$ for every $j\in \mathbb{N}$. 
\end{enumerate}

\begin{proof}[\unskip\nopunct]

Let us begin with (C1) and note that (C2) follows from duality. For the  \emph{if} part, by Theorem~\ref{decreasing and increasing} $(iii)$, it suffices to prove that $k_{q_+, p_-}(r(\cdot))<\infty$. For simplicity, we solve  here the particular case where  $s_1(\cdot)=(r(2k))_k$ tends fast to $2$ and $s_2(\cdot)=(r(2k-1))_k\subset(q_++\epsilon,2]$ for every $k\in \mathbb{N}$ and some  $\epsilon>0$. By Lemma~\ref{thm Lang Nekvinda} and Proposition~\ref{lemma LN} $(i)$ we have $$k_{q_+, p_-}(s_1(\cdot))\eqr k_{q_+, p_-}(2)<\infty.$$ 
Since
$$
1<q_++\frac{\epsilon}{2} < (s_2)_-\leq s_2(\cdot)\leq 2,
$$
by Theorem~\ref{decreasing and increasing} $(i)$ we get $k_{q_+, p_-}(s_2(\cdot))\lessr k_{q_+, p_-}((s_2)_-)<\infty$. Then, $k_{q_+, p_-}(r(\cdot))<\infty$ by Proposition~\ref{lemma LN} $(v)$.

Let us see the converse. First, it is clear that $r(\cdot)$ has no accumulation point $r_0\notin I(p_-, q_+)$. Otherwise, there would exist a subsequence $s(\cdot)$ converging fast to $r_0$ and, consequently,
$$
\infty=k_{q(\cdot), p(\cdot)}(r_0)\eqr k_{q(\cdot), p(\cdot)}(s(\cdot))\leq k_{q(\cdot), p(\cdot)}(r(\cdot)),
$$
which is a contradiction (note that the equality $k_{q(\cdot), p(\cdot)}(r_0)=\infty$ in the previous equation is a consequence of \cite[Theorem~3.1]{BonCarMaz}). Now, suppose that there exists a subsequence $s(\cdot)=(r(k_n))_n\subset (2,+\infty)$  converging slowly to 2 and
take $\epsilon>0$ such that $p_- + \epsilon < q_+ - \epsilon <2$. Reasoning as in the proof of \cite[Theorem~3.1]{BonCarMaz}, it is not difficult to show that
$$
k_{q_+-\epsilon, p_-+\epsilon}(s(\cdot)) \lesssim k_{q(\cdot), p(\cdot)}(s(\cdot)).
$$
Hence, it suffices to prove that $k_{q_+-\epsilon, p_-+\epsilon}(s(\cdot))=\infty$.
We now arrive at the most technical part of the proof. To simplify the exposition, we assume here that 
$$
s(\cdot)=(2+\varepsilon_1, 2+\varepsilon_2, 2+\varepsilon_2, 2+\varepsilon_3, 2+\varepsilon_3, 2+\varepsilon_3,\dots,\underbrace{2+\varepsilon_n, \dots, 2+\varepsilon_n}_{\text{$n$-times}},\dots)
$$
where $(2+\varepsilon_n)_n$ converges slowly to $2$. 
Then, we have
$$
k_{q_+-\epsilon, p_-+\epsilon}(s(\cdot))\geq k_{q_+-\epsilon, p_-+\epsilon}^{(n)}(2+\varepsilon_n)\gtrsim n^{\frac{\varepsilon_n}{2(2+\varepsilon_n)}},
$$
where the last inequality follows from \cite[Section~5]{DefJun} (recall the definition of $k_{q_+-\epsilon, p_-+\epsilon}^{(n)}(2+\varepsilon_n)$ at the beginning of Section~\ref{subsection main results}). But, since $2+\varepsilon_n$ tends slowly to $2$, we have that $\sup_n n^{\varepsilon_n}=\infty$ and, consequently, $k_{q_+-\epsilon, p_-+\epsilon}(s(\cdot))=\infty$ as desired.

Now let us prove (C3). It is clear that if $(r(k))_k$ tends fast to $2$ then $k_{q(\cdot), p(\cdot)}(r(\cdot))<\infty$. For the converse, suppose first that $p_-<2<q_+$. As we did in the proof of (C1), if we take $\epsilon>0$ such that $p_- + \epsilon< 2 < q_+ - \epsilon$ then
$$
k_{q_+-\epsilon, p_-+\epsilon}(r(\cdot))\lesssim k_{q(\cdot), p(\cdot)}(r(\cdot)) <\infty.
$$
Now, by \cite{DefJun} (see Remark in Section~1), we see that $k_{2, 2}(r(\cdot)) \eqsim k_{q_+-\epsilon, p_-+\epsilon}(r(\cdot)) <\infty$ if and only if $\ell^{r(\cdot)}$ is isomorphic to $\ell^2$. By Lemma~\ref{thm Lang Nekvinda}, this is equivalent to saying that $(r(k))_k$ tends fast to $2$. In the case $p_-=2<q_+$ (respectively, $p_-<2=q_+$) the proof follows analogously, taking $\epsilon>0$ such that $p_-=2<q_+-\epsilon$ (respectively, $p_-+\epsilon<2=q_+$). The case $p_-=2=q_+$ is immediate from the mentioned Remark in \cite{DefJun}.
This proves (C3).

The proof of (C4) follows along the same lines as that of (C1).
There is, however, a non-trivial detail to address: for every
 $\epsilon>0$, the interval  $I(p_-+\epsilon, q_+-\epsilon)=[q_+-\epsilon, p_-+\epsilon]$ contains both $p_-$ and $q_+$, which prevent us of showing that  $k_{q_+-\epsilon, p_-+\epsilon}(s(\cdot))=\infty$ whenever $s(\cdot)$ is a subsequence converging either to $q_+$ or $p_-$. This can be fixed considering a sequence $(\delta_n)_n$ of positive numbers converging sufficiently fast to 0 and showing 
that
\begin{equation}\label{ultimo paso C4}
\sup_{n\in \mathbb{N}} k_{q_+-\delta_{n}, p_-+\delta_{n}}(s(\cdot))=\infty.
\end{equation}
From here, we can conclude that $k_{q(\cdot),p(\cdot)}(s(\cdot))=\infty$.
\end{proof}

\section{Applications}\label{applications}
In this section, we provide some applications of our Theorem~\ref{main thm}. First, we characterize the exponents $r(\cdot)\in \mathcal{P}_b(\mathbb{N})$ for which the Fourier transform $\mathcal{F}\colon L^p(\mathbb{R}^d) \to L^{p'}(\mathbb{R}^d)$, $1\leq p\leq 2$, admits a bounded $\ell^{r(\cdot)}$-valued extension. We then focus on two-weight $\ell^{r(\cdot)}$-valued inequalities for  singular integral operators and, finally, we deal with commutators of fractional operators with rough kernels. 

\subsection{Fourier type of $\ell^{r(\cdot)}$ sequence spaces}

The notion of \emph{Fourier type} quantifies the boundedness of the Fourier transform on vector-valued $L^p$ spaces.
A Banach space $X$ has \emph{Fourier type $p \in [1,2]$} if the Fourier transform $\mathcal{F} : L^p(\mathbb{R}^d) \to L^{p'}(\mathbb{R}^d)$ admits a bounded $X$-valued  (see \cite{GarKazKolTor, HNVW1}  for details). In the case where 
$X$ is a sequence space (the setting of our interest), this means that there exists $C>0$ such that
    \begin{equation}\label{extension fourier} 
        \left\| \|(\mathcal{F}(f_k))_{k=1}^N\|_{X} \right\|_{L^{p'}(\mathbb{R}^d)}
        \leq C
        \left\| \|(f_k)_{k=1}^N\|_{X} \right\|_{L^{p}(\mathbb{R}^d)}
    \end{equation}
    holds for every $N\in \mathbb{N}$ and every sequence $(f_k)_{k=1}^N$  in $ L^{p}(\mathbb{R}^d)$. From now on, $M(X,p)$ denotes the operator norm of this bounded extension, that is, the best constant $C>0$ in the \emph{Hausdorff-Young inequality} \eqref{extension fourier}.

The property of having Fourier type has proven useful in various aspects of vector-valued harmonic analysis, including multiplier theorems and the study of operator-valued Fourier multipliers (see \cite{GirWei, RozVer}). In this context, UMD spaces (short for \emph{unconditional martingale differences}) play a crucial role. A Banach space $X$ is a UMD space if $X$-valued martingale differences are unconditional in $L^p(\Omega, X)$ for all $1<p<\infty$. Despite the probabilistic definition, the UMD property is equivalent to many analytic statements and, in many respects, provides the correct setting for vector-valued analysis (see Section~\ref{two weights} below for related results).
It is well known that every UMD space has nontrivial Fourier type. More precisely, if $X$ is a UMD Banach space, then there exists $p \in (1,2]$ such that $X$ has Fourier type $p$ (see \cite[Chapter~7.3]{HNVW2} and \cite{Bou3,GirWei}). Since $\ell^{r(\cdot)}$ spaces are UMD for $r(\cdot)\in \mathcal{P}_b(\mathbb{N})$ (see \cite{LinVerYar}), they automatically possess some nontrivial Fourier type. The aim of this section is to refine this property by identifying the precise conditions on $r(\cdot)$ under which $\ell^{r(\cdot)}$ has Fourier type $p$ for some fixed $1<p\leq 2$ (we exclude the case $p=1$ since every Banach space has Fourier type 1).
In the constant exponent case, it is known (see \cite[Chapter~2.4.b]{HNVW1} or \cite{And,GirWei}) that the space $\ell^r$ has Fourier type $p$ if and only if $r \in [p,p']$. Since the last condition is equivalent to $k_{p,p'}(r)<\infty$, this leads to the following natural question: is the condition $k_{p,p'}(r(\cdot)) < +\infty$ equivalent to saying that $\ell^{r(\cdot)}$ has Fourier type $p$? In Theorem~\ref{Fourier type variable}, we show that this is indeed the case and, consequently, we obtain the desired characterization of those exponents $r(\cdot)\in \mathcal{P}_b(\mathbb{N})$ for which $\ell^{r(\cdot)}$ has Fourier type $p$ for some fixed $1<p\leq 2$. 
The proof of Theorem~\ref{Fourier type variable} follows along the same lines as the proof of Theorem~\ref{main thm}. It relies on some known properties of the constants $M(X,p)$ --in particular, the asymptotic behavior of $M(\ell^n_{r},p)$-- which we summarize in the following lemma (see \cite{And} and the references therein). 
\begin{lemma}\label{lema_constantes_fourier_type}
Let $X$ be a Banach space and $1<p\leq 2$.
\begin{enumerate}
    \item[(i)] $M(S,p)\leq M(X,p)$ for every isometric subspace $S \subseteq X$.
    \item[(ii)] $M(X,p)=M(X',p)$.
    \item[(iii)] Given $n\in\mathbb{N}$ and $1<p'<r<\infty$, we have
    $M(\ell^n_{r},p)\eqsim n^{\frac{1}{p'}-\frac{1}{r}}$.
\end{enumerate}
\end{lemma}

\begin{theorem}\label{Fourier type variable}
    Let $1<p\leq 2$ and $r(\cdot)\in \mathcal{P}_b(\mathbb{N})$. Then $\ell^{r(\cdot)}$ has Fourier type $p$ if and only if $(r(k))_k$ has no accumulation point $r_0\notin [p,p']$ and there is no subsequence $(r(k_j))_j$ with $r(k_j)\notin [p,p']$ converging slowly to either $r_0=p$ or $p'$.
\end{theorem}

\begin{proof}
The sufficiency is clear since $k_{p,p'}(r(\cdot)) < +\infty$ implies that \emph{every} operator $T\colon L^p(\mathbb{R}^d) \to L^{p'}(\mathbb{R}^d)$ admits a $\ell^{r(\cdot)}$-valued extension and, in particular, the Fourier transform does. Therefore, $\ell^{r(\cdot)}$ has Fourier type $p$.

Conversely, assume that $\ell^{r(\cdot)}$ has Fourier type $p$ and suppose that either $r(\cdot)$ has an accumulation point $r_0$
outside $[p,p']$, or there exists a subsequence $s(\cdot)=(r(k_n))_n$ with $r(k_n) \notin [p,p']$ converging slowly to either $p$ or $p'$.
In the first case we may extract a subsequence 
$s(\cdot)=(r(k_n))_n$ converging fast to $r_0 \notin [p,p']$. Then, $\ell^{s(\cdot)}$ is isomorphic to $\ell^{r_0}$, which  fails to have Fourier type $p$. %
By  Lemma~\ref{lema_constantes_fourier_type} $(i)$, $\ell^{r(\cdot)}$ cannot have Fourier type $p$ either.
If, instead, $s(\cdot)=(r(k_n))_n$ converges slowly to either $p$ or $p'$, we apply an argument analogous to the one used in the proof of Theorem~\ref{main thm}~(C4). For this reason, we omit some details which can be completed by checking that proof.
Suppose that $s(\cdot)$ converges slowly to $p'$ (the case where $s(\cdot)$ converges slowly to $p$ follows by a duality argument, using Lemma~\ref{lema_constantes_fourier_type}~$(ii)$).
Assume, without loss of generality by Proposition~\ref{equivalent r} $(vi)$, that $s(\cdot) = (p' + \varepsilon_n)_n$ for some positive non-increasing sequence $(\varepsilon_n)_n$. 
For each $n\in \mathbb{N}$ consider $s_{n}(\cdot)$ defined by
$$s_{n}(i) = \left\{
\begin{array} {c l}
p'+\varepsilon_{n} & \text{if $i\in \{n+1,\dots, 2n-1\}$,}\\
s(i)  & \text{otherwise.}
\end{array}
\right .$$
Since $\ell^{s(\cdot)}$ and $\ell^{s_{n}(\cdot)}$ are isomorphic, there exist constants $C_{n}, D_{n}>0$ such that
$$
C_{n} \|\cdot\|_{s(\cdot)}\leq \|\cdot\|_{s_{n}(\cdot)}\leq D_{n} \|\cdot\|_{s(\cdot)}. 
$$
Now, on the one hand, it is clear that
$$
 M(\ell^{s(\cdot)},p) \geq \frac{C_{n}}{D_{n}}\, M(\ell^{s_{n}(\cdot)},p).
$$
On the other hand, in virtue of Lemma~\ref{lema_constantes_fourier_type} (iii) and \eqref{claims C4} below, we have
$$
M(\ell_{p'+\varepsilon_n}^n,p)\eqsim n^{\frac{1}{p'}-\frac{1}{p'+\varepsilon_n}}\geq n^{\frac{\varepsilon_{n}}{(p'+\varepsilon_n)(p'+\varepsilon_{2n})}}\quad  \text{and} \quad \frac{C_n}{D_n}\eqsim n^{\frac{\varepsilon_{2n}-\varepsilon_n}{(p'+\varepsilon_n)(p'+\varepsilon_{2n})}}.
$$
Then, applying Lemma~\ref{lema_constantes_fourier_type} (i), we obtain
\begin{equation}\label{cadena_de_desigualdades}
    M(\ell^{r(\cdot)},p) \geq M(\ell^{s(\cdot)},p)
   \geq \frac{C_{n}}{D_{n}}\, M(\ell^{s_{n}(\cdot)},p)
   \geq
   \frac{C_{n}}{D_{n}}\, M(\ell_{p'+\varepsilon_n}^n,p)\gtrsim n^{\frac{\varepsilon_{2n}}{(p'+\varepsilon_n)(p'+\varepsilon_{2n})}}
\end{equation}
and, since $\sup_{n\in \mathbb{N}}n^{\varepsilon_{2n}}=\infty$ (see the proof of Theorem~\ref{main thm}), we deduce that $M(\ell^{r(\cdot)},p)=\infty$.
\end{proof}

\subsection{Vector-valued inequalities of singular operators}\label{two weights}
As we already mentioned in the Introduction, a central problem in harmonic analysis is the study of vector-valued extensions of singular integral operators. It is known that many of these operators satisfy $\ell^r$-valued inequalities, which have become fundamental tools in weighted norm inequalities and applications to PDEs. Furthermore, in many cases, these vector-valued extensions remain valid for operators taking values in Banach spaces with the UMD property. For instance, Calderón–Zygmund operators, including the Hilbert transform, admit bounded extensions on $L^p(\mathbb{R}^d,X)$ whenever $1<p<\infty$ and $X$ is a UMD space and, in fact, this property characterizes UMD spaces (see \cite{Bou2}). These results remain valid in the weighted setting: if $w\in A_p$ is a Muckenhoupt weight, then such operators are bounded on $L^p(w,X)$. Recall that the spaces $\ell^{r(\cdot)}$ possess the UMD property and, consequently, $\ell^{r(\cdot)}$-valued inequalities are immediate in this context.   

There exist, however, some settings (like two-weight or off-diagonal settings) in which it is not clear that the UMD property is a sufficient condition for the existence of bounded vector-valued extensions. In this section, we establish some $\ell^{r(\cdot)}$-valued inequalities in these contexts. Although such vector-valued inequalities might also be established through different methods, and even in greater generality, we were unable to find either a proof or a precise statement in the literature.

\subsubsection{Two-weight vector-valued inequalities for  singular operators}
A long-standing problem in harmonic analysis has been to characterize the pairs of weights $(u, v)$ such that a singular (or maximal) operator $T$ is bounded from $L^p(v)$ to $L^p(u)$, for $1<p<\infty$ (here, $L^p(u)$ denotes $L^p(\mathbb{R}^d, u(x)dx)$). 
Many results have been obtained in this direction and many questions remain open. For instance, in \cite{CruMarPer}, the authors proved two-weight norm inequalities $\|T(f)\|_{L^p(u)}\leq C\|f\|_{L^p(v)}$ for Calderón-Zygmund operators $T$, whenever the pair of weights $(u,v)$ satisfy certain \emph{logarithmic bump condition}. This result is, however, far from characterizing \emph{all} the pairs of weights satisfying the desired norm inequality. Even in the particular case of the Hilbert transform, there are some relevant open questions. 
The two-weight problem for the Hilbert transform
$$
H^v(f):=\int_{\mathbb{R}}\frac{1}{x-y}f(y)v(y)dy, \quad x\notin supp(f), \quad supp(f) \,\, \text{compact}
$$
consists of characterizing the pairs $(v, u)$ of non-negative weight functions in $L^1_{loc}(\mathbb{R})$ for which
\begin{equation}\label{two weight hilbert}
\|H^v(f)\|_{L^p(u)}\leq C\|f\|_{L^p(v)}
\end{equation}
holds for every $f\in L^p(v)$, $1<p<\infty$. The Nazarov-Treil-Volberg T1 conjecture on the boundedness of the Hilbert transform from one weighted space $L^2(v)$ to another $L^2(u)$ was demonstrated in \cite{La, LaSaShUr} (see also \cite{Hyt}). Since then, many efforts have been made to characterize the pair of weights $(u, v)$ such that the Hilbert transform is bounded from $L^p(v)$ to $L^p(u)$, for $1<p\neq 2<\infty$. In \cite{HytVuo} the authors address the boundedness of certain dyadic operator appearing in their attempt to develop a two-weight theory for the Hilbert transform in $L^p$. In there, they propose a conjecture (see \cite[Conjecture~4.2]{HytVuo}) which states that \eqref{two weight hilbert} hold if and only if the pair of weights $(u, v)$ satisfies certain quadratic testing conditions in $L^p$. In the very recent work \cite{SawWic}, Sawyer and Wick proved that the conjecture is true for doubling measures.

In this context, vector-valued inequalities appear to be somewhat elusive, since no UMD-valued extensions of the aforementioned operators seem to be available. Nevertheless, some results in this direction are known. For example, \cite[Corollary~1.5]{CruMarPer} can be restated as follows: given a Calderón-Zygmund operator $T$ and a pair of weights $(u,v)$ satisfying a logarithmic bump condition, the inequality
$$
 \left\| \left(\sum_{k=1}^{\infty} |T(f_k)|^r\right)^{1/r} \right\|_{L^p(u^p)}  \leq C \|T\|  \left\| \left(\sum_{k=1}^{\infty} |f_k|^r\right)^{1/r} \right\|_{L^p(v^p)}
$$
holds for every $1<p,r<\infty$.  As a consequence of our Theorem~\ref{main thm},  we derive $\ell^{r(\cdot)}$-valued extensions for these, as well as for the two-weight Hilbert transform. We summarize these results in the following proposition.

\begin{proposition}
Let $1<p<\infty$ and $r(\cdot)\in \mathcal{P}_b(\mathbb{N})$ such that $(r(k))_k$ has no accumulation point $r_0\notin I(p, p)$ and there is no subsequence $(r(k_j))_j$ with $r(k_j)\notin I(p, p)$ converging slowly to $r_0=2$ or $p$ (note that $I(p, p)$ is $[p,2]$ or $[2,p]$ depending on the value of $p$).
    \begin{enumerate}[label=(\roman*)]	
        \item Let $T$ be a Calderón-Zygmund operator and $(u,v)$ a pair of weights satisfying the logarithmic bump condition in \cite[Eq. (1.18)]{CruMarPer}. Then, there exists a constant $C>0$ such that
        $$
        \left\| \|(T(f_k))_{k=1}^N\|_{r(\cdot)} \right\|_{L^{p}(u^p)}  \leq C \left\| \|(f_k)_{k=1}^N\|_{r(\cdot)} \right\|_{L^{p}(v^p)}
        $$ 
        for every $N\in \mathbb{N}$ and every $(f_k)_k\subset L^{p}(v^p)$.
        \item Let $(u, v)$ be doubling measures satisfying the global quadratic testing conditions in \cite[Eq. (4.4)]{HytVuo}. Then, there exists a constant $C>0$ such that
         $$
        \left\| \|(H^v(f_k))_{k=1}^N\|_{r(\cdot)} \right\|_{L^{p}(u)}  \leq C \left\| \|(f_k)_{k=1}^N\|_{r(\cdot)} \right\|_{L^{p}(v)}
        $$ 
        for every $N\in \mathbb{N}$ and every $(f_k)_k\subset L^{p}(v)$.
    \end{enumerate}
\end{proposition}

\subsubsection{Vector-valued inequalities for commutators of fractional integral operators}

Suppose that $0<\alpha<d$, $\Omega(\cdot)$ is homogeneous of degree zero on $\mathbb{R}^d$ and $\Omega(\cdot)\in L^1(\mathbb{S}^{d-1})$. Then, the \emph{fractional integral operator} $I_\Omega^\alpha$ is defined by
$$
I_\Omega^\alpha(f)(x):=\int_{\mathbb{R}^d}\frac{\Omega(x-y)}{|x-y|^{d-\alpha}}f(y)dy.
$$
If we take $\Omega\equiv 1$ then $I_\Omega^\alpha$ is just the Riesz potential $I_\alpha$. The boundedness of the operator $I_\alpha$ is the famous Hardy-Littlewood-Sobolev theorem, which states that 
$$
\|I_\alpha(f)\|_{L^p(\mathbb{R}^d)} \lesssim\|f\|_{L^q(\mathbb{R}^d)}
$$
whenever $1<q<d/\alpha$ and $1/p=1/q-\alpha/d$. The boundedness of $I_\Omega^\alpha$ is proved in \cite{MucWhe} and states that $I_\Omega^\alpha\colon L^q(\mathbb{R}^d)\to L^q(\mathbb{R}^d)$ whenever $1<q<d/\alpha$, $1/p=1/q-\alpha/d$ and $\Omega(\cdot)\in L^s(\mathbb{S}^{d-1})$ for some $s>q'$ (see \cite{CheWuLiu} and the references therein for the same result under some weaker condition on the size of $\Omega$). 

The commutator of the fractional operator $I_\Omega^\alpha$ and $b\in \text{BMO}(\mathbb{R}^d)$ is defined by
$$
[b,I_\Omega^\alpha]f(x)=\int_{\mathbb{R}^d}\frac{\Omega(x-y)}{|x-y|^{d-\alpha}}(b(x)-b(y))f(y)dy,
$$
where $b\in \text{BMO}(\mathbb{R}^d)$ means that
$$
\|b\|_{\text{BMO}}=\sup_{Q\subset \mathbb{R}^d}\frac{1}{|Q|}\int_Q |b(y)-b_Q|dy<\infty,
$$
with $b_Q=|Q|^{-1}\int_Q b(x)dx$. The boundedness of these commutators was proved by Ding and Lu in \cite{DinLu}. Concretely, if $1<p<d/\alpha$, $1/p=1/q-\alpha/d$ and $\Omega(\cdot)\in L^s(\mathbb{S}^{d-1})$ for some $s>q'$ (again, see \cite{CheWuLiu} for weaker condition on the size of $\Omega$), then
$$
\|[b,I_\Omega^\alpha]f\|_{L^p(\mathbb{R}^d)} \lesssim \|b\|_{\text{BMO}}\|f\|_{L^q(\mathbb{R}^d)}.
$$
At this point, it is natural to ask if fractional integral operators and commutators satisfy some vector-valued inequalities. As far as we know, these operators satisfy $\ell^r$-valued inequalities for every $1<r<\infty$ (see, for instance, \cite{CheWuLiu, Saw}) but no results are available concerning more general vector-valued inequalities. In view of our Theorem~\ref{main thm}, we can deduce some $\ell^{r(\cdot)}$-valued inequalities in this context. We state the result only for commutators and in a simplified form (as we already mentioned, for some weaker condition on $\Omega$ see \cite{CheWuLiu}).

\begin{proposition}
    Let $0<\alpha<d$, $1<p<d/\alpha$, $1/p=1/q-\alpha/d$ and suppose that $\Omega(\cdot)$ is homogeneous of degree zero on $\mathbb{R}^d$ and $\Omega(\cdot)\in L^s(\mathbb{S}^{d-1})$ for some $s>q'$. Let $r(\cdot)\in \mathcal{P}_b(\mathbb{N})$ be such that $(r(k))_k$ has no accumulation point $r_0\notin I(p, q)$ and there is no subsequence $(r(k_j))_j$ with $r(k_j)\notin I(p, p)$ converging slowly to $r_0\in I(p,q)$. 
    Then, for $b\in \text{BMO}(\mathbb{R}^d)$ there exists a constant $C>0$ such that
    $$
    \left\| \|([b,I_\Omega^\alpha]f_k)_{k=1}^N\|_{r(\cdot)} \right\|_{L^{p}(\mathbb{R}^d)}  \leq C \|b\|_{\text{BMO}} \left\| \|(f_k)_{k=1}^N\|_{r(\cdot)} \right\|_{L^{q}(\mathbb{R}^d)}.
    $$
\end{proposition}
Beyond the context discussed above, Theorem~\ref{main thm} allows for $\ell^{r(\cdot)}$-valued extensions of operators in more general scenarios. In the next remark we point out two such cases, leaving the precise formulation of the corresponding vector-valued inequalities to the interested reader.

\begin{remark}\rm
\begin{enumerate}
    \item[$(i)$] In \cite{RafSam}, the authors consider fractional integral operators of variable order $\alpha(\cdot)$ with rough kernels, defined by
$$
I_{\Omega}^{\alpha(\cdot)}(f)(x)=\int_{\mathbb{R}^d} \frac{\Omega(x-y)}{|x-y|^{d-\alpha(x)}}f(y)\,dy,
$$
where $\Omega(\cdot)\in L^1(\mathbb{S}^{d-1})$ is a homogeneous function of degree zero on $\mathbb{R}^d$. In the mentioned article it is proved that if $U\subset \mathbb{R}^d$ is a bounded open set, $\Omega(\cdot)\in L^s(\mathbb{S}^{d-1})$, $1<s<\infty$, $q(\cdot)\in \mathcal{P}_b(U)$ satisfy certain $\log$-condition
and
$$
\inf_{x\in U}\alpha(x)>0, \quad \sup_{x\in U}\alpha(x)q(x)<d, \quad \text{and}\quad s\geq (q'(\cdot))_+,
$$
then the operator $I_\Omega^{\alpha(\cdot)}$ is bounded from $L^{q(\cdot)}(U)$ into $L^{p(\cdot)}(U)$, where $\frac{1}{p(\cdot)}=\frac{1}{q(\cdot)}-\frac{\alpha(\cdot)}{d}$. In \cite[Corollary~4.4]{BonCarMaz} we obtained some $\ell^r$-valued inequalities for these fractional operators of variable order. As an immediate consequence of Theorem~\ref{main thm} we can obtain now some new $\ell^{r(\cdot)}$-valued inequalities for the mentioned operators.
    \item[$(ii)$] In \cite{IbaVal} the authors study the boundedness of commutators of integral operators with more than one singularity in the kernel, in the setting of variable Lebesgue spaces. Without entering into details, let $0<\alpha<d$, $m\in \mathbb{N}$, $0<\alpha_i<d$ such that $\alpha_1+\cdots+\alpha_m=d-\alpha$ and $A_i$ be matrices satisfying certain invertibility conditions (see \cite[Eq. (H)]{IbaVal}). Then, for any bounded function $f$ with compact support, consider
    $$
    T_{\alpha,m}(f)(x):=\int_{\mathbb{R}^d} k_1(x-A_1y)\cdots k_m(x-A_my)f(y)dy,
    $$
    where each $k_i$ satisfy appropriate size and regularity conditions. Then, for exponents $p(\cdot), q(\cdot)\in \mathcal{P}(\mathbb{R}^d)$ satisfying $\frac{1}{p(\cdot)}=\frac{1}{q(\cdot)}-\frac{\alpha}{d}$ and certain local control and control at infinity properties, the commutators (furthermore, the $k$-order commutators) of $T_{\alpha,m}$ and $b\in \text{BMO}(\mathbb{R}^d)$ are bounded from $L^{q(\cdot)}(\mathbb{R}^d)$ into $L^{p(\cdot)}(\mathbb{R}^d)$ (see \cite[Theorem~1.5]{IbaVal}). In this context, we can also obtain $\ell^{r(\cdot)}$-valued inequalities as a consequence of Theorem~\ref{main thm}. 
\end{enumerate}
\end{remark}

\subsection{Further applications} 
To finish this section, we briefly discuss some additional applications.

\begin{enumerate}
    \item[$(i)$] According to \cite[Corollary~1]{DefJun}, a Banach space $E$ is isomorphic to a subspace of a quotient of some $L^p(\mu)$ if and only if $k_{p,p}(E)<\infty$. In view of our Theorem~\ref{main thm}, $\ell^{r(\cdot)}$ is isomorphic to a subspace of a quotient of some $L^p(\mu)$ ($1<p<\infty$) if and only if $(r(k))_k$ has no accumulation point $r_0\notin I(p, p)$ (note that $I(p, p)=[p,2]$ or $[2,p]$) and there is no subsequence $(r(k_j))_j\notin I(p, p)$ converging slowly to some $r_0\in I(p, p)$.
    \item[$(ii)$] In \cite{DieHasRou} the authors introduce Triebel-Lizorkin spaces $F_{p(\cdot), r(\cdot)}^{\alpha(\cdot)}(\mathbb{R}^d)$ with variable smoothness and integrability. Loosely speaking, given variable exponents $\alpha(\cdot), p(\cdot), r(\cdot)\in \mathcal{P}(\mathbb{R}^d)$ satisfying appropriate boundedness and decay conditions, and a suitable function $\varphi$ in the Schwartz space $\mathcal{S}(\mathbb{R}^d)$, the space $F_{p(\cdot), r(\cdot)}^{\alpha(\cdot)}(\mathbb{R}^d)$ is defined to be the space of distributions $f\in \mathcal{S}'$ with
    \begin{equation}\label{def TL}
        \|f\|_{F_{p(\cdot), r(\cdot)}^{\alpha(\cdot)}}:= \left\| \|(2^{k\alpha(x)}\varphi_k \ast f(x))_k\|_{\ell_k^{r(x)}} \right\|_{L_x^{p(\cdot)}} <\infty,
    \end{equation}
    where $\varphi_k(x)=2^{kx}\varphi(2^kx)$.
    Two comments are needed in order to clarify the above definition. First, for a family of functions $g_k\colon \mathbb{R}^d\to \mathbb{R}$ we write
    $$
    \|(g_k(x))_k\|_{\ell_k^{r(x)}}:=\left(\sum_k |g_k(x)|^{r(x)}\right)^{\frac{1}{r(x)}}.
    $$
   Second, since the mapping $x\mapsto \|(g_k(x))_k\|_{\ell_k^{r(x)}}$ is a function of $x\in \mathbb{R}^d$ and can be measured in $L^{p(\cdot)}$, we write $\left\| \|(g_k(x))_k\|_{\ell_k^{r(x)}} \right\|_{L_x^{p(\cdot)}}$ to indicate that the integration variable is $x$. Now, as the authors mention in \cite{DieHasRou}, the absence of vector-valued maximal functions inequalities is the main difficulty when generalizing Triebel-Lizorkin spaces to the variable setting. Moreover, they show in \cite[Section~5]{DieHasRou} that the inequality
    \begin{equation}\label{vector fail}
        \left\| \|(Mf_k(x))_k\|_{\ell_k^{r(x)}} \right\|_{L_x^{p(\cdot)}}\leq C \left\| \|(f_k(x))_k\|_{\ell_k^{r(x)}} \right\|_{L_x^{p(\cdot)}}
    \end{equation}
    (here, $M$ denotes the Hardy-Littlewood maximal operator) does not hold, unless $r(\cdot)$ is constant. The lack of inequalities like \eqref{vector fail} seems to be at odds with our Theorem~\ref{main thm}, which establishes the validity of $\ell^{r(\cdot)}$-valued inequalities for a broad class of linear operators. However, as we see from the definition of variable Triebel-Lizorkin spaces, the variable exponent $r(\cdot)$ considered in \cite{DieHasRou} belongs to $\mathcal{P}(\mathbb{R}^d)$ while we are considering variable exponents $r(\cdot)\in \mathcal{P}(\mathbb{N})$. This suggest the possibility of consider a new class of Triebel-Lizorkin type spaces, changing the norm $\|\cdot\|_{\ell_k^{r(x)}}$ in \eqref{def TL} by the norm $\|\cdot\|_{r(\cdot)}$, where $r(\cdot)$ is a variable exponent in $\mathcal{P}(\mathbb{N})$.
    \item[$(iii)$] Following \cite{GalHer} we say that an operator between Banach lattices $T\colon X\to Y$ is \emph{$(r_1(\cdot), r_2(\cdot))$-regular} if there is a constant $K>0$ such that
\begin{equation}\label{def regular op}
\left\| \|(Tx_k)_{k=1}^N\|_{r_1(\cdot)}\right\|_Y \leq K \left\| \|(x_k)_{k=1}^N\|_{r_2(\cdot)}\right\|_X
\end{equation}
for every finite sequence $(x_k)_{k=1}^N$. The smallest constant $K>0$ satisfying \eqref{def regular op} is denoted by $\|T\|_{\mathcal{R}}$ and defines a norm on the space $\mathcal{R}_{(r_1(\cdot),r_2(\cdot))}(X,Y)$ of all $(r_1(\cdot), r_2(\cdot))$-regular operators from $X$ into $Y$. This is a generalization of the notion of $(r_1, r_2)$-regular operator studied in \cite{SanTra}. 
In \cite[Corollary~4.5]{SanTra} it is shown that if there exist $1<r<\infty$ such that $r_2\leq r\leq r_1$ and $r\in I(p,q)$, then $\mathcal{R}_{(r_1,r_2)}(L^q(\mu), L^p(\nu))=\mathcal{L}(L^q(\mu), L^p(\nu))$.
As a consequence of Theorem~\ref{main thm} we extend \cite[Corollary~4.5]{SanTra} to the variable setting. Concretely, let
 $(\Omega_1,\nu)$ and $(\Omega_2,\mu)$ be non-atomic measure spaces, $p(\cdot)\in \mathcal{P}_b(\Omega_1,\nu)$, $q(\cdot)\in \mathcal{P}_b(\Omega_2,\mu)$ and $r_1(\cdot), r_2(\cdot)\in \mathcal{P}_b(\mathbb{N})$. Then, if there exist $r(\cdot)\in \mathcal{P}_b(\mathbb{N})$ such that $r_2(k)\leq r(k)\leq r_1(k)$ for every $k\in \mathbb{N}$, $(r(k))_k$ has no accumulation point $r_0\notin I(p_-, q_+)$ and there is no subsequence $(r(k_j))_j$ with $r(k_j)\notin I(p_-, q_+)$ converging slowly to some $r_0\in I(p_-, q_+)$, then $$\mathcal{R}_{(r_1(\cdot),r_2(\cdot))}(L^{q(\cdot)}(\mu), L^{p(\cdot)}(\nu))=\mathcal{L}(L^{q(\cdot)}(\mu), L^{p(\cdot)}(\nu)).$$
 \end{enumerate}

\section{Proof of Theorem~\ref{main thm}}\label{proof of main thm}

In this section, we give the full-detailed proof of Theorem~\ref{main thm}. Recall that the proof is divided into the following four cases.
\begin{enumerate}
\item[(C1)] Case $p_-<q_+<2$: \\ $k_{q(\cdot), p(\cdot)}(r(\cdot))<\infty$ if and only if $(r(k))_k$ has no accumulation point $r_0\notin (q_+,2]$ and there is no subsequence $(r(k_j))_j$ with $r(k_j)>2$ converging slowly to 2.
\item[(C2)] Case $2<p_-<q_+$: \\ $k_{q(\cdot), p(\cdot)}(r(\cdot))<\infty$ if and only if $(r(k))_k$ has no accumulation point $r_0\notin [2,p_-)$ and there is no subsequence $(r(k_j))_j$ with $r(k_j)<2$ converging slowly to 2. 
\item[(C3)] Case $p_-\leq 2 \leq q_+$: \\ $k_{q(\cdot), p(\cdot)}(r(\cdot))<\infty$ if and only if $(r(k))_k$ tends fast to 2.
\item[(C4)] Case $q_+\leq p_-$: \\  $k_{q(\cdot), p(\cdot)}(r(\cdot))<\infty$ if and only if $(r(k))_k$ has no accumulation point $r_0\notin I(p_-, q_+)$ and there is no subsequence $(r(k_j))_j\notin I(p_-, q_+)$ converging slowly to $r_0\in I(p_-, q_+)$.
\end{enumerate}
\textbf{Case (C1).} Assume first that $(r(k))_k$ has no accumulation point $r_0\notin (q_+,2]$ and that there is no subsequence $(r(k_j))_j$ with $r(k_j)>2$ converging slowly to 2. Note that, by Theorem~\ref{decreasing and increasing} $(iii)$, it suffices to prove that $k_{q_+, p_-}(r(\cdot))<\infty$. By hypothesis, we know that there exist $\epsilon>0$ and sets $\mathbb{A}_1, \mathbb{A}_2\subset \mathbb{N}$, $\mathbb{A}_i=\{k_n^i:\,\, n\in \mathbb{N}\}$, such that: $\mathbb{N}\setminus \mathbb{A}_1\cup \mathbb{A}_2$ is finite,
\begin{center}
$r(k^1_n)>2$ for all $k^1_n\in \mathbb{A}_1$ and $s_1(\cdot)=(r(k^1_n))_n$ tends fast to $2$ if $\mathbb{A}_1$ is infinite,
\end{center}
and 
\begin{center}
    $s_2(\cdot)=(r(k^2_n))_n\subset (q_+ + \epsilon, 2]$ for all $k^2_n\in \mathbb{A}_2$.
\end{center}
Now, if $\mathbb{A}_2$ is finite then $\mathbb{A}_1$ is a cofinite set and, by Lemma~\ref{thm Lang Nekvinda},  the norms in $\ell^{r(\cdot)}$ and $\ell^2$ are equivalent. Hence, by Proposition~\ref{lemma LN} $(i)$ we obtain $$k_{q_+, p_-}(r(\cdot))\eqr k_{q_+, p_-}(2)<\infty.$$
Arguing similarly, if $\mathbb{A}_1$ is finite then $\mathbb{A}_2$ is cofinite and we have that $k_{q_+, p_-}(r(\cdot))\eqr k_{q_+, p_-}(s_2(\cdot))$. Then, since
$$
1<q_++\frac{\epsilon}{2} < (s_2)_-\leq s_2(\cdot)\leq 2,
$$
by Theorem~\ref{decreasing and increasing} $(i)$ we have $k_{q_+, p_-}(s_2(\cdot))\lessr k_{q_+, p_-}((s_2)_-)<\infty$, which gives the desired statement. Finally, if both $\mathbb{A}_1$ and $\mathbb{A}_2$ are infinite, arguing as in the previous cases we obtain that 
$$
k_{q_+, p_-}(s_1(\cdot))<\infty \quad \text{and}\quad k_{q_+, p_-}(s_2(\cdot))<\infty.
$$ 
Since $\mathbb{A}_1\cup \mathbb{A}_2$ is cofinite, then $k_{q_+, p_-}(r(\cdot))<\infty$ by Proposition~\ref{lemma LN} $(v)$.

Suppose now that $k_{q(\cdot), p(\cdot)}(r(\cdot)) <\infty$. If $r_0\notin I(p_-, q_+)$ were an accumulation point of $r(\cdot)$, then there would exist a subsequence $s(\cdot)$ converging fast to $r_0$ and, consequently,
$$
k_{q(\cdot), p(\cdot)}(r_0)\eqr k_{q(\cdot), p(\cdot)}(s(\cdot))\leq k_{q(\cdot), p(\cdot)}(r(\cdot)).
$$
But $k_{q(\cdot), p(\cdot)}(r_0)=\infty$ by \cite[Theorem~3.1]{BonCarMaz} and, hence, $k_{q(\cdot), p(\cdot)}(r(\cdot))=\infty$, which is a contradiction. Then, we need to prove that there is no subsequence $s(\cdot)=(r(k_n))_n$ with $r(k_n)>2$ converging slowly to $2$. Suppose, on the contrary, that such a subsequence exists.
Take $\epsilon>0$ such that $p_- + \epsilon < q_+ - \epsilon <2$ and define the subsets
\begin{equation*}
		\Omega_2^{q_+-\epsilon}=\lbrace x\in\Omega_2:\,\,q(x)>q_+-\epsilon\rbrace
	\quad
	\text{and}
	\quad
		\Omega_1^{p_-+\epsilon}=\lbrace x\in\Omega_1:\,\,p(x)<p_-+\epsilon\rbrace.
	\end{equation*}
Notice that  $\mu(\Omega_2^{q_+-\epsilon})>0$ and $\nu(\Omega_1^{p_-+\epsilon})>0$ and that $(\Omega_1^{p_-+\epsilon}, \nu)$ and $(\Omega_2^{q_+-\epsilon}, \mu)$ are not union of finitely many atoms (since $(\Omega_1, \nu)$ and $(\Omega_2, \mu)$ are non-atomic). Then, by Lemma~\ref{David Lebon} and the monotonicity properties we have
\begin{eqnarray*}
k_{q(\cdot), p(\cdot)}(r(\cdot))&\geq& k_{q(\cdot), p(\cdot)}(s(\cdot))= k_{L^{q(\cdot)}(\Omega_2), L^{p(\cdot)}(\Omega_1)}(s(\cdot))\geq k_{L^{q(\cdot)}(\Omega_2^{q_+-\epsilon}), L^{p(\cdot)}(\Omega_1^{p_-+\epsilon})}(s(\cdot)) \\
&\gtrsim& k_{L^{q_+-\epsilon}(\Omega_2^{q_+-\epsilon}), L^{p_-+\epsilon}(\Omega_1^{p_-+\epsilon})}(s(\cdot))
= k_{q_+-\epsilon, p_-+\epsilon}(s(\cdot)),
\end{eqnarray*}
where in the last equality we use that the same constant $k_{q, p}(s(\cdot))$ works for all measure spaces $(\Omega_2, \mu), (\Omega_1, \nu)$ provided that  $L^{q}(\Omega_2, \mu)$ and $L^p(\Omega_1, \nu)$ are infinite-dimensional 
\cite{DefJun, Jun}.
Now, let $\varepsilon_n>0$ be such that $s(\cdot)=(2+\varepsilon_n)_n$. In virtue of Proposition~\ref{equivalent r} $(vi)$, we may assume that $(\varepsilon_n)_n$ is non-increasing.
For each $n\in \mathbb{N}$ we define $s_{n}(\cdot)$ by
$$s_{n}(i) = \left\{
\begin{array} {c l}
2+\varepsilon_{n} & \text{if $i\in \{n+1,\dots, 2n-1\}$,}\\
s(i)  & \text{otherwise.}
\end{array}
\right .$$
It is clear that $\ell^{s(\cdot)}$ is isomorphic to $\ell^{s_{n}(\cdot)}$ and, consequently, there exist constants $C_{n}, D_{n}>0$ such that
$$
C_{n} \|\cdot\|_{s(\cdot)}\leq \|\cdot\|_{s_{n}(\cdot)}\leq D_{n} \|\cdot\|_{s(\cdot)}. 
$$
This implies that
$$
\frac{C_{n}}{D_{n}}\,k_{q_+-\epsilon, p_-+\epsilon}(s_{n}(\cdot))\leq k_{q_+-\epsilon, p_-+\epsilon}(s(\cdot))
$$
and, hence, it suffices to show that
\begin{equation}\label{ultimo paso C1}
\sup_{n\in \mathbb{N}} \frac{C_n}{D_n}\, k_{q_+-\epsilon, p_-+\epsilon}(s_n(\cdot))=\infty
\end{equation}
in order to obtain the desired contradiction.
Let us prove that
\begin{equation}\label{claims}
\frac{C_n}{D_n}\eqsim n^{-\frac{\varepsilon_n}{2(2+\varepsilon_n)} + \frac{\varepsilon_{2n}}{2(2+\varepsilon_n)}} \quad \text{and}\quad k_{q_+-\epsilon, p_-+\epsilon}^{(n)}(2+\varepsilon_n)\geq K n^{\frac{\varepsilon_n}{2(2+\varepsilon_n)}}
\end{equation}
for every $n\in \mathbb{N}$ and some constant $K>0$ independent of $n$. Fix any $n_0\in \mathbb{N}$.
On the one hand, since $s(\cdot)\leq s_{n_0}(\cdot)$ we have $\ell^{s(\cdot)} \hookrightarrow \ell^{s_{n_0}(\cdot)}$ with norm less than or equal to 2 (see, for instance, \cite[Lemma~3.3.6]{DieHarHasRuz}). On the other hand, by \cite[Theorem~3.6]{LanNek} we know that, for any $0<c<1$, the inclusion $\ell^{s_{n_0}(\cdot)} \hookrightarrow \ell^{s(\cdot)}$ has norm less than or equal to 
$$
2^{1/2}\left((5\cdot 2^{1/2}+1)\frac{\max(1,M_c)^{1/2}}{c}+1\right),
$$
where
$$
M_c:=\sum_{i=1}^{n_0-1} c^{\frac{1}{\frac{1}{2+\varepsilon_{n_0+i}} - \frac{1}{2+\varepsilon_{n_0}}}}.
$$
Here we assume, without loss of generality, that $\varepsilon_{n_0}\neq \varepsilon_{n_0+i}$ for every $1\leq i\leq n_0-1$ (otherwise, the estimate below for $M_c$ becomes even simpler).
Note that, since 
$$
\frac{(2+\varepsilon_{n_0})(2+\varepsilon_{n_0+i})}{\varepsilon_{n_0}-\varepsilon_{n_0+i}}\geq \frac{2(2+\varepsilon_{n_0})}{\varepsilon_{n_0}-\varepsilon_{n_0+i}}\geq \frac{2(2+\varepsilon_{n_0})}{\varepsilon_{n_0}-\varepsilon_{2n_0}}
$$
(the last inequality holds because $(\varepsilon_n)_n$ is non-increasing), we obtain
$$
M_c=\sum_{i=1}^{n_0-1} c^{\frac{(2+\varepsilon_{n_0})(2+\varepsilon_{n_0+i})}{\varepsilon_{n_0}-\varepsilon_{n_0+i}}} \leq \sum_{i=1}^{n_0-1} c^{\frac{2(2+\varepsilon_{n_0})}{\varepsilon_{n_0}-\varepsilon_{2n_0}}} \leq n_0 c^{\frac{2(2+\varepsilon_{n_0})}{\varepsilon_{n_0}-\varepsilon_{2n_0}}}.
$$
Taking $c_0=n_0^{-\frac{\varepsilon_{n_0}-\varepsilon_{2n_0}}{2(2+\varepsilon_{n_0})}}$ we have $M_{c_0}\leq 1$ and, consequently, the norm of the inclusion $\ell^{s_{n_0}(\cdot)} \hookrightarrow \ell^{s(\cdot)}$ is bounded by $C\cdot n_0^{\frac{\varepsilon_{n_0}-\varepsilon_{2n_0}}{2(2+\varepsilon_{n_0})}}$ for some universal constant $C>0$ (independent of $n_0$). Then,
$$
C_{n_0} \|\cdot\|_{s(\cdot)} \leq \|\cdot\|_{s_{n_0}(\cdot)}\leq D_{n_0} \|\cdot\|_{s(\cdot)}
$$
for $C_{n_0}=C^{-1} n_0^{-\frac{\varepsilon_{n_0}-\varepsilon_{2n_0}}{2(2+\varepsilon_{n_0})}}$ and $D_{n_0}=2$. Since $n_0\in \mathbb{N}$ was arbitrary, this proves that $\frac{C_n}{D_n}\eqsim n^{-\frac{\varepsilon_n}{2(2+\varepsilon_n)} + \frac{\varepsilon_{2n}}{2(2+\varepsilon_n)}}$.
The proof of $k_{q_+-\epsilon, p_-+\epsilon}^{(n)}(2+\varepsilon_n)\geq K n^{\frac{\varepsilon_n}{2(2+\varepsilon_n)}}$ is essentially contained in \cite[Section~5]{DefJun}. There, it is shown that, fixed $n\in \mathbb{N}$,
$$
m^{\frac{1}{2}-\frac{1}{2+\varepsilon_n}}\leq 2C k_{q_+-\epsilon, p_-+\epsilon}^{(m)}(2+\varepsilon_n) \quad \text{for every $m\in \mathbb{N}$,}
$$
where $C= \left(2C_2\left(\ell_{(2+\varepsilon_n)'}^{m}\right)C_2(M)\right)^{3/2}$. Here, $C_2(X)$ (resp. $T_2(X)$) is the \emph{cotype 2 constant} (resp. \emph{type 2 constant}) of a Banach space $X$ and $M$ is a quotient of some $L^{q_+-\epsilon}$. Note that 
$C_2(\ell_{(2+\varepsilon_n)'}^{m})$ can be easily bounded by a constant independent of $n$ and $m$, since
$$
C_2(\ell_{(2+\varepsilon_n)'}^{m})\leq T_2(\ell_{(2+\varepsilon_n)}^m)\leq \sqrt{2+\varepsilon_n}\leq \sqrt{2+\varepsilon_1}
$$
(see \cite[8.5 and 8.6]{DefFlo} for the last inequalities). On the other hand, by \cite[Proposition~11.11]{DieJarTon} $C_2(M)\le T_2(M^*)\le T_2(L^{(q_+-\epsilon)'})$, which is finite. Then, there exists a constant $K>0$, independent of $n,m$, such that
$$
m^{\frac{1}{2}-\frac{1}{2+\varepsilon_n}}\leq K k_{q_+-\epsilon, p_-+\epsilon}^{(m)}(2+\varepsilon_n)
$$
and the claim follows by putting $m=n$.

Now, going back to \eqref{ultimo paso C1} and taking \eqref{claims} into account, we obtain
$$
\frac{C_n}{D_n}\, k_{q_+-\epsilon, p_-+\epsilon}(s_n(\cdot))\gtrsim n^{-\frac{\varepsilon_n}{2(2+\varepsilon_n)}+\frac{\varepsilon_{2n}}{2(2+\varepsilon_n)}} k_{q_+-\epsilon, p_-+\epsilon}^{(n)}(2+\varepsilon_n)\geq K n^{\frac{\varepsilon_{2n}}{2(2+\varepsilon_n)}}.
$$
Then, it suffices to show that $\sup_{n\in \mathbb{N}}n^{\varepsilon_{2n}}=\infty$ or, equivalently,
$$
\sup_{n\in \mathbb{N}}\varepsilon_{2n}\log(n)=\infty.
$$
Suppose, on the contrary, that there exist $M>0$ such that
$
\varepsilon_{2n}\log(n)\leq M
$
for every $n\in \mathbb{N}$.
In virtue of the monotonicity of $(\varepsilon_n)_n$ we deduce that
$$
\log(n)\leq \frac{M}{\varepsilon_{2n}} \quad \text{and}\quad \log(n)\leq \frac{M}{\varepsilon_{2n+1}}
$$
for every $n\in \mathbb{N}$. Now, there exists $0<c_0<1$ such that $\sum_{n=1}^\infty c_0^{\log(n)}<\infty$ and, hence,
$$
\sum_{n=1}^\infty c_0^{\frac{M}{\varepsilon_{n}}}= \sum_{n=1}^\infty c_0^{\frac{M}{\varepsilon_{2n}}} + \sum_{n=0}^\infty c_0^{\frac{M}{\varepsilon_{2n+1}}}<\infty
$$
which is a contradiction since $2+\varepsilon_n \to 2$ slowly.

\noindent\textbf{Case (C2).} Follows from (C1) and the duality property proved in Proposition~\ref{duality}.

\noindent\textbf{Case (C3).} This case is proved in full generality in Section~\ref{sketch proof}.

\noindent\textbf{Case (C4).} Let us prove the case $q_+< 2< p_-$ (the cases $2\leq q_+\leq p_-$ and $q_+\leq p_-\leq 2$ can be treated analogously). Suppose that $(r(k))_k$ has no accumulation point $r_0\notin [q_+, p_-]$ and that there is no subsequence $(r(k_j))_j\notin [q_+, p_-]$ converging slowly to either $q_+$ or $p_-$. As in (C1),  it suffices to prove that $k_{q_+, p_-}(r(\cdot))<\infty$. The proof is similar to that of (C1), but in this case, we know that there exist sets $\mathbb{A}_i=\{k_n^i:\,\, n\in \mathbb{N}\}\subset \mathbb{N}$, $i=1,2,3$, such that $\mathbb{N}= \mathbb{A}_1\cup \mathbb{A}_2\cup \mathbb{A}_3$,
\begin{center}
    $r(k_n^1)>p_-$ for all $k_n^1\in \mathbb{A}_1$ and $s_1(\cdot)=(r(k_n^1))_n$ tends fast to $p_-$ if $\mathbb{A}_1$ is infinite,
\end{center}
\begin{center}
    $r(k_n^2)<q_+$ for all $k_n^2\in \mathbb{A}_2$ and $s_2(\cdot)=(r(k_n^2))_n$ tends fast to $q_+$ if $\mathbb{A}_2$ is infinite
\end{center}
and
\begin{center}
    $s_3(\cdot)=(r(k_n^3))_n\subset [q_+, p_-]$ for all $k_n^3\in \mathbb{A}_3$.
\end{center}
Then, we should analyze different cases depending on which of these sets are finite or infinite. We prove one of these cases,  the others being completely analogous. For instance, if $\mathbb{A}_1, \mathbb{A}_3$ are infinite and $\mathbb{A}_2$ is finite then, in virtue of Proposition~\ref{lemma LN} $(v)$, it suffices to show that 
$$
k_{q_+, p_-}(s_1(\cdot))<\infty \quad \text{and}\quad k_{q_+, p_-}(s_3(\cdot))<\infty.
$$
On the one hand, the finiteness of $k_{q_+, p_-}(s_1(\cdot))$ follows from Proposition~\ref{lemma LN} $(i)$, since $\ell^{s_1(\cdot)}$ and $\ell^{p_-}$ have equivalent norms. On the other hand, we split $s_3(\cdot)$ into two subsequences:
\begin{center}
    $s_3^1(\cdot)=(r(k_{1,n_j}^3))_j\subset [q_+, 2]$ and $s_3^2(\cdot)=(r(k_{2,n_j}^3))_j\subset (2, p_-]$, 
\end{center}
where $\mathbb{A}_3=\{k_{1,n_j}^3:\,\, j\in \mathbb{N}\}\cup \{k_{2,n_j}^3:\,\, j\in \mathbb{N}\}$. Then, by items $(i)$ and $(ii)$ in Theorem~\ref{decreasing and increasing}, we have
$$
k_{q_+, p_-}(s_3^1(\cdot))\lessr k_{q_+, p_-}(q_+)<\infty \quad \text{and}\quad k_{q_+, p_-}(s_3^2(\cdot))\lessr k_{q_+, p_-}(p_-)<\infty
$$
and, by Proposition~\ref{lemma LN} $(v)$, we obtain $k_{q_+, p_-}(s_3(\cdot))<\infty$.

Now assume that $k_{q(\cdot), p(\cdot)}(r(\cdot)) <\infty$. Reasoning as in (C1), it is clear that $r(\cdot)$ has no accumulation point $r_0\notin [q_+, p_-]$. Then, we only need to prove that there is no subsequence $s(\cdot)=(r(k_n))_n$ with $r(k_n)\notin [q_+, p_-]$ converging slowly to either $q_+$ or $p_-$. Suppose, on the contrary, that such a subsequence exists and let us prove that $k_{q(\cdot), p(\cdot)}(r(\cdot)) =\infty$. 
We will prove the case in which $s(\cdot)$ tends slowly to $p_-$, the other case follows by duality, noting that $s'(\cdot)$ tends slowly to $(q')_-$ whenever $s(\cdot)$ converges slowly to $q_+$.  
As in (C1), we may assume that $s(\cdot)=(p_-+\varepsilon_n)_n$ with $(\varepsilon_n)_n$ being a non-increasing sequence. Take $(\delta_{n})_n$ such that 
\begin{center}
$0<\delta_n<\varepsilon_{2n}$ \quad and \quad $\sup_n n^{\delta_n}<\infty$.    
\end{center}
For each $n\in \mathbb{N}$ we define $s_{n}(\cdot)$  by
$$s_{n}(i) = \left\{
\begin{array} {c l}
p_-+\varepsilon_{n} & \text{if $i\in \{n+1,\dots, 2n-1\}$,}\\
s(i)  & \text{otherwise.}
\end{array}
\right .$$
Again, reasoning as in (C1), by Lemma~\ref{David Lebon} and monotonicity properties we have
\begin{eqnarray*}
k_{q(\cdot), p(\cdot)}(r(\cdot))&\geq& k_{q(\cdot), p(\cdot)}(s(\cdot))= k_{L^{q(\cdot)}(\Omega_2), L^{p(\cdot)}(\Omega_1)}(s(\cdot))\geq k_{L^{q(\cdot)}(\Omega_2^{q_+-\delta_{n}}), L^{p(\cdot)}(\Omega_1^{p_-+\delta_{n}})}(s(\cdot))\\ &\gtrsim& k_{q_+-\delta_{n}, p_-+\delta_{n}}(s(\cdot)).
\end{eqnarray*}
Since $\ell^{s(\cdot)}$ is isomorphic to $\ell^{s_{n}(\cdot)}$, there exist constants $C_{n}, D_{n}>0$ such that
$$
C_{n} \|\cdot\|_{s(\cdot)}\leq \|\cdot\|_{s_{n}(\cdot)}\leq D_{n} \|\cdot\|_{s(\cdot)}. 
$$
This implies that
$$
\frac{C_{n}}{D_{n}}\,k_{q_+-\delta_{n}, p_-+\delta_{n}}(s_{n}(\cdot))\leq k_{q_+-\delta_{n}, p_-+\delta_{n}}(s(\cdot))
$$
and, hence, it suffices to show that
\begin{equation}\label{ultimo paso C4}
\sup_{n\in \mathbb{N}} \frac{C_n}{D_n}\, k_{q_+-\delta_{n}, p_-+\delta_{n}}(s_n(\cdot))=\infty.
\end{equation}
Now, in order to prove \eqref{ultimo paso C4} we will show that:
\begin{equation}\label{claims C4}
\frac{C_n}{D_n}\eqsim n^{\frac{\varepsilon_{2n}-\varepsilon_n}{(p_-+\varepsilon_n)(p_-+\varepsilon_{2n})}}  \quad \text{and}\quad k_{q_+-\delta_n, p_-+\delta_n}^{(n)}(p_-+\varepsilon_n)\geq K n^{\frac{\varepsilon_n-\delta_n}{(p_-+\varepsilon_n)(p_-+\varepsilon_{2n})}}
\end{equation}
for every $n\in \mathbb{N}$ and some constant $K>0$ independent of $n$ (we follow the same lines of the proof of  \eqref{claims} in (C1)). 
Fixed $n_0\in \mathbb{N}$ it is clear that $s(\cdot)\leq s_{n_0}(\cdot)$ and, consequently, $\ell^{s(\cdot)} \hookrightarrow \ell^{s_{n_0}(\cdot)}$ with norm less than or equal to 2. On the other hand, by \cite[Theorem~3.6]{LanNek} we know that, for any $0<c<1$, the inclusion $\ell^{s_{n_0}(\cdot)} \hookrightarrow \ell^{s(\cdot)}$ has norm less than or equal to 
$$
2^{1/p_-}\left((5\cdot 2^{1/p_-}+1)\frac{\max(1,M_c)^{1/p_-}}{c}+1\right),
$$
where
$$
M_c:=\sum_{i=1}^{n_0-1} c^{\frac{1}{\frac{1}{p_-+\varepsilon_{n_0+i}} - \frac{1}{p_-+\varepsilon_{n_0}}}}.
$$
Note that, since $(\varepsilon_n)_n$ is non-increasing and $0<c<1$, 
we have
$$
M_c=\sum_{i=1}^{n_0-1} c^{\frac{(p_-+\varepsilon_{n_0})(p_-+\varepsilon_{n_0+i})}{\varepsilon_{n_0}-\varepsilon_{n_0+i}}} \leq \sum_{i=1}^{n_0-1} c^{\frac{(p_-+\varepsilon_{n_0})(p_-+\varepsilon_{2n_0})}{\varepsilon_{n_0}-\varepsilon_{2n_0}}} \leq n_0 c^{\frac{(p_-+\varepsilon_{n_0})(p_-+\varepsilon_{2n_0})}{\varepsilon_{n_0}-\varepsilon_{2n_0}}}.
$$
Taking $c_0=n_0^{-\frac{\varepsilon_{n_0}-\varepsilon_{2n_0}}{(p_-+\varepsilon_{n_0})(p_-+\varepsilon_{2n_0})}}$ we have $M_{c_0}\leq 1$ and, consequently, the norm of the inclusion $\ell^{s_{n_0}(\cdot)} \hookrightarrow \ell^{s(\cdot)}$ is bounded by $C\cdot n_0^{\frac{\varepsilon_{n_0}-\varepsilon_{2n_0}}{(p_-+\varepsilon_{n_0})(p_-+\varepsilon_{2n_0})}}$ for some universal constant $C>0$ (independent of $n_0$). Then,
$$
C_{n_0} \|\cdot\|_{s(\cdot)} \leq \|\cdot\|_{s_{n_0}(\cdot)}\leq D_{n_0} \|\cdot\|_{s(\cdot)}
$$
for $C_{n_0}=C^{-1} n_0^{-\frac{\varepsilon_{n_0}-\varepsilon_{2n_0}}{(p_-+\varepsilon_{n_0})(p_-+\varepsilon_{2n_0})}}$ and $D_{n_0}=2$. Since $n_0\in \mathbb{N}$ was arbitrary, we get ${C_n}/{D_n}\eqsim n^{\frac{\varepsilon_{2n}-\varepsilon_n}{(p_-+\varepsilon_{n})(p_-+\varepsilon_{2n})}}$.

Now, following the proof of The proof of Theorem (2a) from \cite[Section~6]{DefJun} and tracking the constants, we can see 
\begin{eqnarray*}
k_{q_+-\delta_n, p_-+\delta_n}^{(m)}(p_-+\varepsilon_n) &\geq &  \frac{\pi_{(q_+-\delta_n)'}(id: \ell_2^m\to \ell_{(p_-+\epsilon_n)'}^m)}{i_{(p_-+\delta_m)'}(id: \ell_{(p_-+\epsilon_n)}^m \to \ell_2^m)} \\ 
&\ge& K(q_+-\delta_n,  p_-+\delta_n, p_-+\varepsilon_n) \   m^{\frac{1}{p_-+\delta_{n}}-\frac{1}{p_-+\varepsilon_n}} \end{eqnarray*}
for all $m\in \N$, where $\pi_{t}$ and $i_t$ denote the $t$-summing and $t$-integral norms. The constant   $K(q_+-\delta_n,  p_-+\delta_n, p_-+\varepsilon_n)$ are combinations of the constants in Khintchine's inequalities in $L_\eta$ for $\eta$ depending on  $q_+-\delta_n$, $p_-+\delta_n$ and $p_-+\varepsilon_n$ (see \cite[Chapter 22]{Pie}). Since $\delta_n$ and $\varepsilon_n$ go to $0$, it is easy to show that the $K(q_+-\delta_n,  p_-+\delta_n, p_-+\varepsilon_n)$'s are uniformly bounded below, so there exist $K>0$ such that 
$$k_{q_+-\delta_n, p_-+\delta_n}^{(m)}(p_-+\varepsilon_n) \ge K
m^{\frac{1}{p_-+\delta_{n}}-\frac{1}{p_-+\varepsilon_n}}  \quad \text{for every $m\in \mathbb{N}$}.
$$

Then, the second inequality in \eqref{claims C4} follows by putting $m=n$ and noting that
$$
\frac{\varepsilon_n-\delta_n}{(p_-+\varepsilon_n)(p_-+\delta_{n})} \geq \frac{\varepsilon_n-\delta_n}{(p_-+\varepsilon_n)(p_-+\varepsilon_{2n})}.
$$

Now, going back to \eqref{ultimo paso C4} and taking \eqref{claims C4} into account, we obtain
$$
\frac{C_n}{D_n}\, k_{q_+-\delta_n, p_-+\delta_n}(s_n(\cdot))\gtrsim n^{\frac{\varepsilon_{2n}-\varepsilon_n}{(p_-+\varepsilon_{n})(p_-+\varepsilon_{2n})}} k_{q_+-\delta_n, p_-+\delta_n}^{(n)}(p_-+\varepsilon_n)\geq K n^{\frac{\varepsilon_{2n}-\delta_n}{(p_-+\varepsilon_{n})(p_-+\varepsilon_{2n})}}.
$$
Then, it suffices to show that $\sup_{n\in \mathbb{N}}n^{\varepsilon_{2n}-\delta_n}=\infty$. Since $\sup_n n^{\delta_n}<\infty$, this is equivalent to showing that $\sup_{n\in \mathbb{N}}n^{\varepsilon_{2n}}=\infty$ which follows exactly as in the proof of (C1). \hfill $\qed$

\noindent \textbf{Acknowledgements.} The authors wish to thank David Cruz-Uribe for suggesting the study of $\ell^{r(\cdot)}$-valued inequalities.

\end{document}